\documentclass[11pt]{amsart}
\usepackage[T1]{fontenc}
\usepackage{lmodern}
\usepackage[margin=1.2in]{geometry}
\usepackage{amsmath,amssymb,amsthm,mathtools}
\usepackage[shortlabels]{enumitem}
\usepackage{microtype}
\usepackage{booktabs}
\usepackage{tikz}
\usetikzlibrary{arrows.meta,calc,decorations.pathreplacing,decorations.markings,positioning,patterns,fit,backgrounds}
\usepackage{tikz-cd}
\usepackage[colorlinks=true,linkcolor=blue!55!black,citecolor=green!35!black,urlcolor=blue!55!black]{hyperref}

\newtheorem{theorem}{Theorem}[section]
\newtheorem{lemma}[theorem]{Lemma}
\newtheorem{proposition}[theorem]{Proposition}
\newtheorem{corollary}[theorem]{Corollary}
\newtheorem{conjecture}[theorem]{Conjecture}
\theoremstyle{definition}
\newtheorem{definition}[theorem]{Definition}
\theoremstyle{remark}
\newtheorem{remark}[theorem]{Remark}
\numberwithin{equation}{section}

\newcommand{\Z}{\mathbb Z}
\newcommand{\Q}{\mathbb Q}
\newcommand{\F}{\mathbb F}
\renewcommand{\Pr}{\mathbb P}
\newcommand{\Ex}{\mathbb E}
\newcommand{\cA}{\mathcal A}
\newcommand{\cB}{\mathcal B}
\newcommand{\cE}{\mathcal E}
\newcommand{\cF}{\mathcal F}
\newcommand{\cT}{\mathcal T}
\newcommand{\ind}{\mathbf 1}
\newcommand{\eps}{\varepsilon}
\newcommand{\Cech}{\check C}

\DeclareMathOperator{\lk}{lk}
\DeclareMathOperator{\st}{st}
\DeclareMathOperator{\coker}{coker}
\DeclareMathOperator{\im}{im}
\DeclareMathOperator{\rank}{rank}
\DeclareMathOperator{\tors}{tors}
\DeclareMathOperator{\diam}{diam}
\DeclareMathOperator{\codeg}{codeg}
\DeclareMathOperator{\Bin}{Bin}
\DeclareMathOperator{\Hom}{Hom}

\tikzset{
  vtx/.style={circle,fill=black,inner sep=0pt,minimum size=4.2pt},
  vtxw/.style={circle,draw=black,fill=white,inner sep=0pt,minimum size=4.6pt,line width=0.6pt},
}

\hypersetup{pdftitle={Integer homology of random flag complexes and bouquets of 3-spheres},pdfauthor={Meet Mehta},pdfsubject={Random flag complexes, integer homology},pdfkeywords={random flag complex, clique complex, integer homology, torsion, bouquet of spheres}}

\begin{document}

\title[Integer homology of random flag complexes]{Integer homology of random flag complexes\\ and bouquets of $3$-spheres}

\author{Meet Mehta}
\address{ORCID \href{https://orcid.org/0009-0000-3256-1337}{0009-0000-3256-1337}}


\begin{abstract}
Let $X(n,p)$ be the flag complex of the Erd\H{o}s--R\'enyi graph $G(n,p)$. We prove that for every fixed $\eps>0$ and $K>0$, if $p\ge n^{-2/7+\eps}$ then $H_2(X(n,p);\Z)=0$ with probability at least $1-n^{-K}$. Combined with Malen's collapsibility theorem and Kahle's theorem on simple connectivity, this shows that for $n^{-2/7+\eps}\le p\le n^{-1/4-\eps}$ the complex $X(n,p)$ is, with high probability, homotopy equivalent to a bouquet of $(1+o(1))\binom n4p^6$ spheres of dimension $3$. This proves Kahle's bouquet-of-spheres conjecture for $k=3$ in that range. Along the way we prove that $H_1(X(m,r);\Z)=0$ with probability at least $1-\exp(-m^{c'})$ whenever $(m-2)r^2\ge m^{c}$, and, by an induction on the degree through common neighbourhoods, that $X(n,p)$ is $k$-connected for $p\ge n^{-2/(4k-1)+\eps}$ for every $k\ge2$, improving the exponent $1/(2k+1)$ of Kahle. The proof of the main theorem combines an a priori bound on the order of $H_2$, read off from the vertex filtration, with a potential argument along the edge process in the spirit of Hoffman, Kahle and Paquette, and with a reduction of the nerve part of $H_2$ to suspensions.
\end{abstract}

\maketitle
\section{Introduction}\label{sec:intro}

Let $G(n,p)$ denote the Erd\H{o}s--R\'enyi random graph~\cite{ER} on $[n]=\{1,\dots,n\}$, in which every pair is an edge independently with probability $p$, and let $X(n,p)$ be its flag complex, or clique complex: the simplicial complex on $[n]$ whose faces are the cliques of $G(n,p)$. Random flag complexes were introduced by Kahle~\cite{K09}; see \cite{K14s,K17} for surveys. Throughout, $p=p(n)$, and an event holds \emph{with high probability} (w.h.p.) if its probability tends to $1$ as $n\to\infty$.

\subsection{Background}
The rational homology of $X=X(n,p)$ is well understood. Kahle~\cite{K14} proved that for fixed $k\ge1$ and $\eps>0$,
\[
H_k(X;\Q)=0\ \text{w.h.p. if}\ p\ge\Bigl(\frac{(k/2+1+\eps)\log n}{n}\Bigr)^{1/(k+1)},
\]
and $H_k(X;\Q)\ne0$ w.h.p. if $((k+1+\eps)/n)^{1/k}\le p\le((k/2+1-\eps)\log n/n)^{1/(k+1)}$. So for $p=n^{-\alpha}$ with $1/(k+1)<\alpha<1/k$, the rational homology of $X$ is concentrated in degree $k$. Kahle conjectured that the homotopy type follows suit.

\begin{conjecture}[Kahle {\cite[Conjecture~5.2]{K14}}]\label{conj:bouquet}
Let $k\ge3$ and $\eps>0$ be fixed. If $n^{-1/k+\eps}\le p\le n^{-1/(k+1)-\eps}$, then w.h.p.\ $X(n,p)$ is homotopy equivalent to a bouquet of $k$-dimensional spheres.
\end{conjecture}

The restriction $k\ge3$ is necessary: for $n^{-1/2+\eps}\le p\le n^{-1/3-\eps}$ the fundamental group of $X(n,p)$ is w.h.p.\ nontrivial (Babson~\cite{Ba}; see also Costa, Farber and Horak~\cite{CFH}), so $X$ is not a bouquet of $2$-spheres.

Malen~\cite{Ma} proved that for fixed $k\ge0$ and $p\le n^{-1/(k+1)-\eps}$, w.h.p.\ all faces of $X(n,p)$ of dimension greater than $k$ can be removed by elementary collapses, so that $X$ is homotopy equivalent to a complex of dimension at most $k$. For $k\ge3$ and $p\ge n^{-1/k+\eps}$ the complex is also simply connected, by Kahle's theorem~\cite[Theorem~3.4]{K09}. By the theorems of Hurewicz and Whitehead, Conjecture~\ref{conj:bouquet} is therefore equivalent to the vanishing of $H_i(X;\Z)$ for $2\le i\le k-1$ in the stated range; rationally these groups vanish by~\cite{K14}, so what is at stake is torsion, as Malen points out~\cite[Sections~1 and~4]{Ma}. For $k=3$ the conjecture is equivalent to
\[
H_2(X(n,p);\Z)=0\quad\text{w.h.p.\ for }n^{-1/3+\eps}\le p\le n^{-1/4-\eps}.
\]

Integer homology of random flag complexes is much less understood than rational homology~\cite{K17}. Garland's method~\cite{Ga,BS}, on which~\cite{K14} rests, works over fields of characteristic zero and does not see torsion. To our knowledge the only integral vanishing result for $H_2(X(n,p);\Z)$ in this regime comes from Kahle's connectivity theorem~\cite[Theorem~3.4]{K09}: $X(n,p)$ is $2$-connected w.h.p.\ if $p^5n-5\log n\to\infty$, which requires $p\ge n^{-1/5}$ up to logarithmic factors. In degree one, the cycle space of $G(n,p)$ is spanned by triangles over $\F_2$ above the sharp threshold~\cite{DHK}. For the Linial--Meshulam random $d$-complex~\cite{LM,MW}, the threshold for the vanishing of $H_{d-1}(\,\cdot\,;\Z)$ is known~\cite{HKP17,LP,NP}, and experiments show that the torsion can be enormous close to that threshold~\cite{KLNP}.

\subsection{Results}
Our main theorem gives integral vanishing of $H_2$ well below $n^{-1/5}$.

\begin{theorem}\label{thm:main}
For every fixed $\eps>0$ and $K>0$ there is $n_0$ such that for all $n\ge n_0$ and all $p\in[n^{-2/7+\eps},1]$,
\[
\Pr\bigl[H_2(X(n,p);\Z)\ne0\bigr]\le n^{-K}.
\]
\end{theorem}

Together with the results of Malen and Kahle quoted above, Theorem~\ref{thm:main} proves Conjecture~\ref{conj:bouquet} for $k=3$ in the range $n^{-2/7+\eps}\le p\le n^{-1/4-\eps}$, and also identifies the number of spheres.

\begin{corollary}\label{cor:bouquet}
Let $\eps>0$ be fixed and $n^{-2/7+\eps}\le p\le n^{-1/4-\eps}$. Then w.h.p.
\[
X(n,p)\simeq\bigvee_{i=1}^{\beta}S^3,\qquad\text{where }\beta=\rank H_3(X(n,p);\Z)\ \text{ satisfies }\ \frac{\beta}{\binom n4p^6}\longrightarrow1\ \text{in probability.}
\]
\end{corollary}

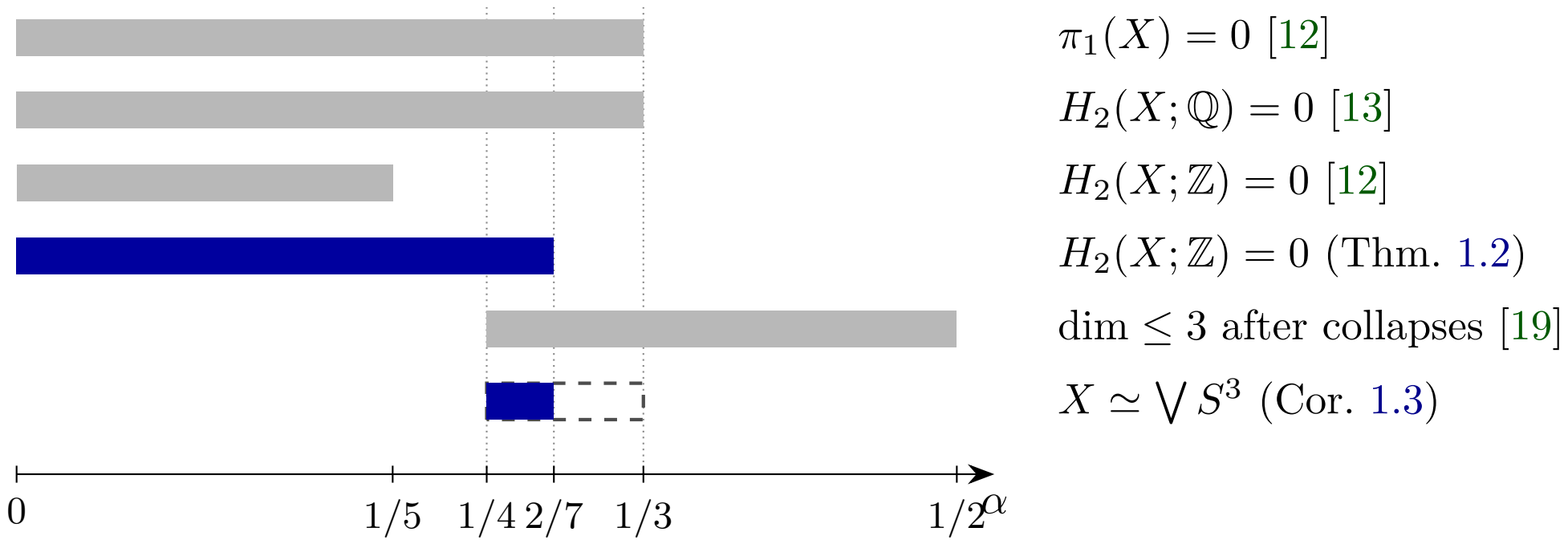
\begin{figure}[t]
\centering
\begin{tikzpicture}[x=15.5cm,y=1cm,font=\small]
\def\h{0.30}
\colorlet{ours}{blue!62!black}
\colorlet{known}{black!28}
\foreach \a in {0.25,0.285714,0.333333}{\draw[densely dotted,black!45] (\a,0) -- (\a,3.85);}
\draw[-{Stealth[length=2.2mm]}] (0,0) -- (0.52,0) node[below=1pt]{$\alpha$};
\foreach \a/\l in {0/0,0.2/{1/5},0.25/{1/4},0.285714/{2/7},0.333333/{1/3},0.5/{1/2}}{
  \draw (\a,0.07) -- (\a,-0.07) node[below,font=\footnotesize]{$\l$};}
\fill[known] (0,3.45) rectangle (0.333333,3.45+\h);
\node[right] at (0.545,3.45+\h/2) {$\pi_1(X)=0$ \cite{K09}};
\fill[known] (0,2.85) rectangle (0.333333,2.85+\h);
\node[right] at (0.545,2.85+\h/2) {$H_2(X;\Q)=0$ \cite{K14}};
\fill[known] (0,2.25) rectangle (0.2,2.25+\h);
\node[right] at (0.545,2.25+\h/2) {$H_2(X;\Z)=0$ \cite{K09}};
\fill[ours] (0,1.65) rectangle (0.285714,1.65+\h);
\node[right] at (0.545,1.65+\h/2) {$H_2(X;\Z)=0$ (Thm.~\ref{thm:main})};
\fill[known] (0.25,1.05) rectangle (0.5,1.05+\h);
\node[right] at (0.545,1.05+\h/2) {$\dim\le3$ after collapses \cite{Ma}};
\draw[dashed,thick,black!70] (0.25,0.45) rectangle (0.333333,0.45+\h);
\fill[ours] (0.25,0.45) rectangle (0.285714,0.45+\h);
\node[right] at (0.545,0.45+\h/2) {$X\simeq\bigvee S^3$ (Cor.~\ref{cor:bouquet})};
\end{tikzpicture}
\caption{The regime $p=n^{-\alpha}$; smaller $\alpha$ means a denser graph. Grey bars are earlier results, blue bars are proved here, and the dashed box is the range of Conjecture~\ref{conj:bouquet} for $k=3$. Each bar shows the range of fixed $\alpha$ for which the statement holds w.h.p.}
\label{fig:axis}
\end{figure}

The proof of Theorem~\ref{thm:main} uses integral vanishing of $H_1$ in the links of vertices, at many scales simultaneously and with failure probabilities that survive union bounds over all vertices. We prove the following.

\begin{theorem}\label{thm:deg1}
For every $c\in(0,1]$ there are $c'>0$ and $m_0$ such that for all $m\ge m_0$ and all $r\in(0,1]$ with $(m-2)r^2\ge m^{c}$,
\[
\Pr\bigl[H_1(X(m,r);\Z)\ne0\bigr]\le\exp(-m^{c'}).
\]
\end{theorem}

The rational version of Theorem~\ref{thm:deg1}, at the sharp threshold $p=((3/2+\eps)\log n/n)^{1/2}$, is due to Kahle~\cite{K14}, and the version over $\F_2$ to DeMarco, Hamm and Kahn~\cite{DHK}. Since $H_1=\pi_1^{\mathrm{ab}}$, Theorem~\ref{thm:deg1} and Babson's theorem~\cite[Theorem~1.1]{Ba} give the following.

\begin{corollary}\label{cor:perfect}
Let $\eps>0$ be fixed and $n^{-1/2+\eps}\le p\le n^{-1/3-\eps}$. Then w.h.p.\ the fundamental group of $X(n,p)$ is a nontrivial perfect group.
\end{corollary}

Finally, the homology of $X(n,p)$ can be computed from that of the common neighbourhoods of sets of vertices, which are again random flag complexes, at a smaller density relative to their size. Starting this induction from Theorems~\ref{thm:deg1} and~\ref{thm:main}, which have polynomially small failure probabilities, improves Kahle's connectivity exponent in every degree $k\ge2$.

\begin{theorem}\label{thm:allk}
Let $k\ge2$ and $\eps>0$ be fixed. If $p\ge n^{-2/(4k-1)+\eps}$, then $X(n,p)$ is $k$-connected w.h.p. Moreover, for every fixed $K>0$ and all large $n$,
\[
\Pr\bigl[\widetilde H_i(X(n,p);\Z)\ne0\text{ for some }i\le k\bigr]\le n^{-K},
\]
uniformly in $p\ge n^{-2/(4k-1)+\eps}$.
\end{theorem}

\begin{table}[t]
\centering
\begin{tabular}{@{}cccc@{}}
\toprule
$k$ & Kahle~\cite{K09}: $1/(2k+1)$ & Theorem~\ref{thm:allk}: $2/(4k-1)$ & rational threshold~\cite{K14}: $1/(k+1)$\\
\midrule
$2$ & $1/5=0.200$ & $2/7\approx0.286$ & $1/3\approx0.333$\\
$3$ & $1/7\approx0.143$ & $2/11\approx0.182$ & $1/4=0.250$\\
$4$ & $1/9\approx0.111$ & $2/15\approx0.133$ & $1/5=0.200$\\
$5$ & $1/11\approx0.091$ & $2/19\approx0.105$ & $1/6\approx0.167$\\
\bottomrule
\end{tabular}
\medskip
\caption{Exponents $\alpha$ such that $X(n,n^{-\alpha'})$ is $k$-connected w.h.p.\ for every fixed $\alpha'<\alpha$. The last column is the threshold for $H_k(X;\Q)=0$, an upper bound for any such exponent.}
\label{tab:exponents}
\end{table}

\subsection{Overview of the proof of Theorem~\ref{thm:main}}
\begin{figure}[t]
\centering
\begin{tikzpicture}[
  box/.style={draw,rounded corners=2pt,align=center,font=\footnotesize,inner sep=3pt,text width=3.55cm,minimum height=0.95cm},
  ours/.style={box,fill=blue!6},
  ext/.style={box,fill=black!4,dashed,text width=3.2cm},
  oursw/.style={draw,rounded corners=2pt,align=center,font=\footnotesize,inner sep=3pt,text width=4.9cm,minimum height=0.95cm,fill=blue!6},
  arr/.style={-{Stealth[length=1.7mm]},semithick,black!70}]
\node[ext]  (g)  at (-4.2,0)    {Garland \cite{Ga,BS},\\ spectral gaps \cite{HKP}};
\node[ours] (l1) at (0,0)       {Theorem~\ref{thm:deg1}\\ $H_1(X(m,r);\Z)=0$};
\node[ext]  (k)  at (-4.2,-1.35) {rational vanishing\\ of $H_2$ \cite{K14}};
\node[ours] (l2) at (0,-1.35)   {Theorem~\ref{thm:tors}\\ a priori bound on $|H_2|$};
\node[ours] (l3) at (0,-2.7)    {Lemma~\ref{lem:pot}\\ the potential};
\node[ours] (l4) at (0,-4.05)   {Proposition~\ref{prop:half}\\ one bounded suspension};
\node[ours] (l5) at (0,-5.4)    {Corollary~\ref{cor:allsus}\\ all bounded suspensions,\\ in $G$ and every $G+e$};
\node[ours] (r1) at (5.0,0)     {Proposition~\ref{prop:Phi}\\ $\ker\Phi$ = suspensions};
\node[ours] (r2) at (5.0,-1.35) {Lemma~\ref{lem:pillow}\\ pillows generate $H_2(M)$};
\node[ours] (r3) at (5.0,-2.7)  {Lemma~\ref{lem:pole}\\ pillows from suspensions};
\node[ours] (r4) at (5.0,-4.05) {Lemmas~\ref{lem:cn},~\ref{lem:cech}\\ diameters, \v Cech nerve};
\node[oursw] (b1) at (2.5,-6.95) {Theorem~\ref{thm:main-alpha}: Theorem~\ref{thm:main}\\ at $p=n^{-\alpha}$ with $\tfrac14<\alpha<\tfrac27$};
\node[oursw] (b2) at (2.5,-8.3) {Theorem~\ref{thm:main} for all $p\ge n^{-2/7+\eps}$\\ (monotonicity, Proposition~\ref{prop:mono})};
\node[ours] (b3) at (0,-9.75)   {Corollary~\ref{cor:bouquet}\\ bouquet of $3$-spheres};
\node[ours] (b4) at (5.0,-9.75) {Theorem~\ref{thm:allk}\\ $k$-connectivity};
\node[ext]  (m)  at (-4.2,-9.75) {collapsibility \cite{Ma},\\ $\pi_1=0$ \cite{K09}};
\draw[arr] (g) -- (l1);
\draw[arr] (k) -- (l2);
\draw[arr] (l1) -- (l2);
\draw[arr] (l2) -- (l3);
\draw[arr] (l3) -- (l4);
\draw[arr] (l4) -- (l5);
\draw[arr] (l5) -- (b1);
\begin{scope}[on background layer]
\node[draw=black!45,rounded corners=4pt,fill=black!2,inner sep=5pt,fit=(r1)(r4),label={[font=\footnotesize,black!60]above:structure of $H_2$, Sections~\ref{sec:star}--\ref{sec:cn}}] (rgroup) {};
\end{scope}
\draw[arr] (rgroup.south) -- (b1);
\draw[arr] (b1) -- (b2);
\draw[arr] (b2) -- (b3);
\draw[arr] (b2) -- (b4);
\draw[arr] (m) -- (b3);
\end{tikzpicture}
\caption{Structure of the proof. Dashed boxes are results from the literature.}
\label{fig:plan}
\end{figure}
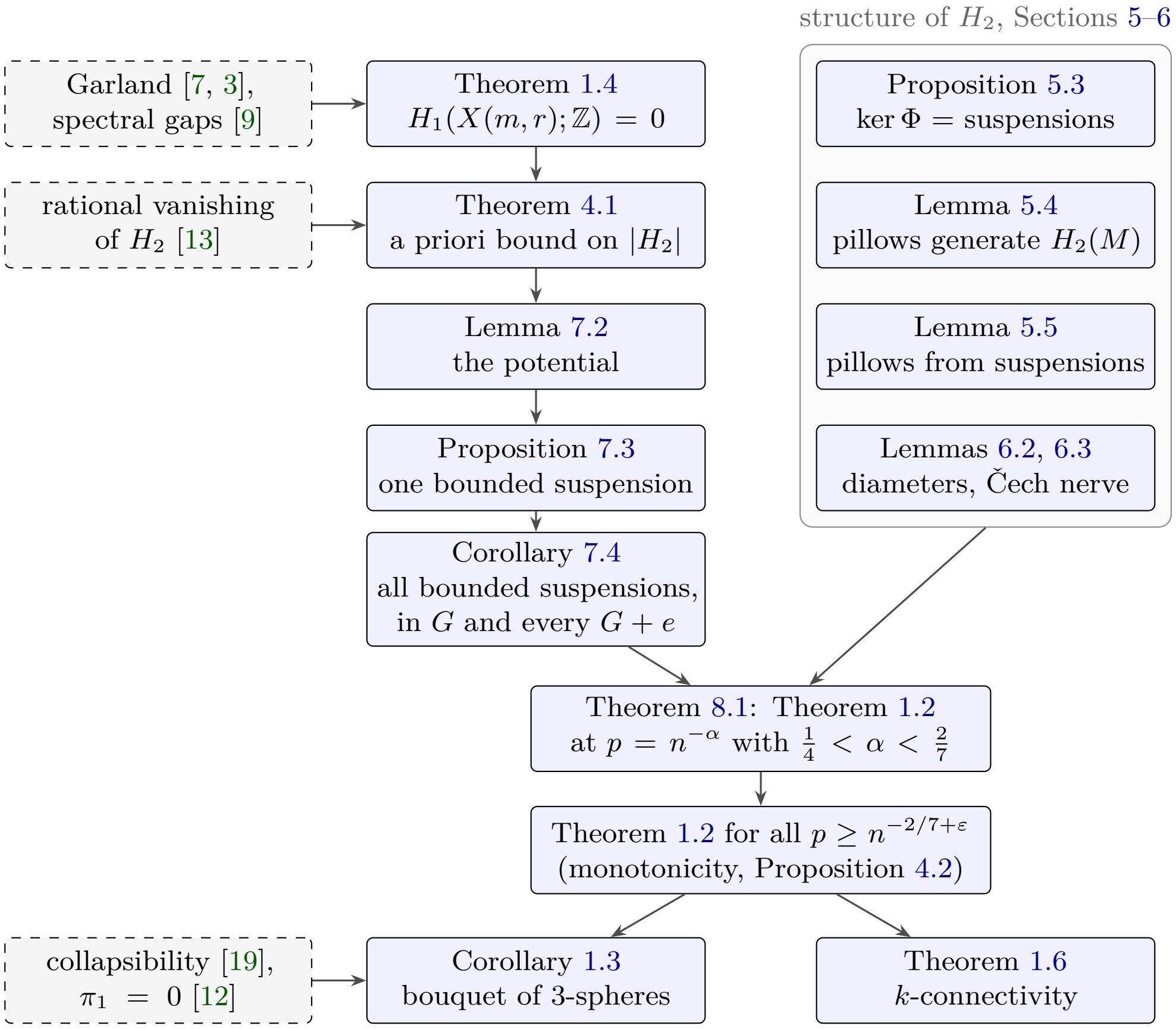

By the monotonicity of $H_2$ along the edge process above $n^{-1/3}$ (Proposition~\ref{prop:mono}), it suffices to prove Theorem~\ref{thm:main} for $p=n^{-\alpha}$ with a fixed $\alpha\in(1/4,2/7)$. The proof has four parts; Figure~\ref{fig:plan} shows how they fit together.

\smallskip\noindent\emph{(1) An a priori bound.} Adding a vertex whose link $L$ satisfies $H_1(L;\Z)=0$ cannot create $H_2$: by Mayer--Vietoris, $H_2$ of the old complex maps onto $H_2$ of the new one. By Theorem~\ref{thm:deg1}, applied to the links, this holds for every vertex added after a fixed set $W_1$ of $w_1=\lceil n^{c}p^{-3}\rceil$ vertices. So $H_2(X;\Z)$ is a quotient of $H_2(X[W_1];\Z)$. That group is finite by Kahle's rational theorem, and Hadamard's inequality bounds its order by $2^{f_2(X[W_1])}=2^{(1+o(1))n^{3c}p^{-6}/6}$ (Theorem~\ref{thm:tors}). Thus $\log_2|H_2(X;\Z)|\le n^{3c}p^{-6}$, a bound that does not grow with the number of vertices.

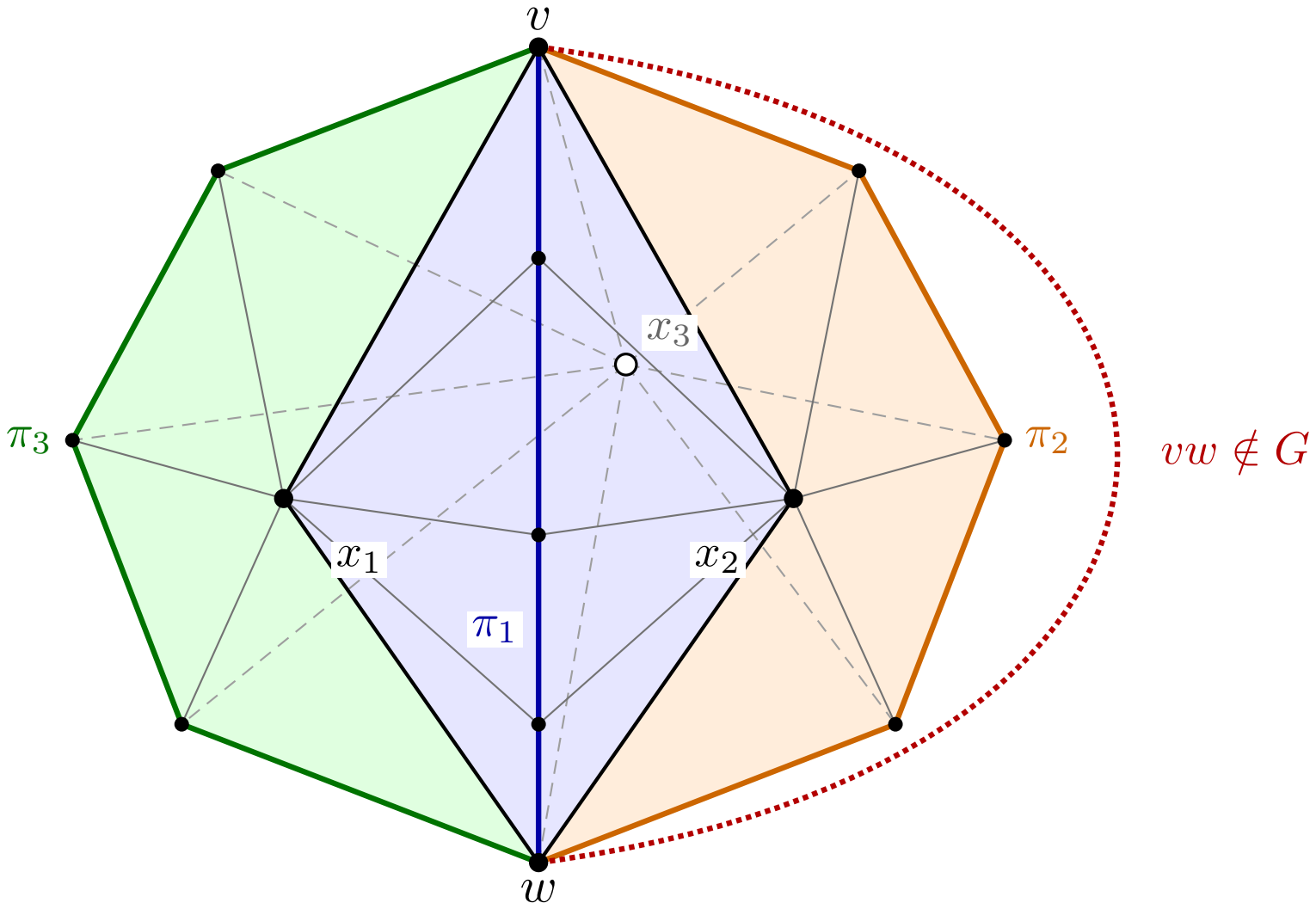
\begin{figure}[t]
\centering
\begin{tikzpicture}[scale=1.12,lbl/.style={fill=white,inner sep=1pt,font=\small}]
\coordinate (v) at (0,2.8);
\coordinate (w) at (0,-2.8);
\coordinate (x1) at (-1.75,-0.3);
\coordinate (x2) at (1.75,-0.3);
\coordinate (x3) at (0.6,0.62);
\coordinate (a1) at (0,1.35); \coordinate (b1) at (0,-0.55); \coordinate (c1) at (0,-1.85);
\coordinate (a3) at (-2.2,1.95); \coordinate (b3) at (-3.2,0.1); \coordinate (c3) at (-2.45,-1.85);
\coordinate (a2) at (2.2,1.95); \coordinate (b2) at (3.2,0.1); \coordinate (c2) at (2.45,-1.85);
\fill[blue!10] (v) -- (x1) -- (w) -- (x2) -- cycle;
\fill[green!12] (v) -- (a3) -- (b3) -- (c3) -- (w) -- (x1) -- cycle;
\fill[orange!14] (v) -- (x2) -- (w) -- (c2) -- (b2) -- (a2) -- cycle;
\begin{scope}[densely dashed,black!38]
\draw (v) -- (x3) -- (w);
\foreach \p in {a2,b2,c2,a3,b3,c3}{\draw (x3) -- (\p);}
\end{scope}
\begin{scope}[black!55,thin]
\foreach \p in {a1,b1,c1}{\draw (x1) -- (\p); \draw (x2) -- (\p);}
\foreach \p in {a3,b3,c3}{\draw (x1) -- (\p);}
\foreach \p in {a2,b2,c2}{\draw (x2) -- (\p);}
\end{scope}
\draw[thick] (v) -- (x1) -- (w);
\draw[thick] (v) -- (x2) -- (w);
\draw[very thick,blue!65!black] (v) -- (a1) -- (b1) -- (c1) -- (w);
\draw[very thick,green!45!black] (v) -- (a3) -- (b3) -- (c3) -- (w);
\draw[very thick,orange!80!black] (v) -- (a2) -- (b2) -- (c2) -- (w);
\draw[densely dotted,very thick,red!70!black] (v) .. controls (5.3,2.1) and (5.3,-2.1) .. (w);
\node[red!70!black,font=\small,anchor=west] at (4.15,0.05) {$vw\notin G$};
\foreach \p in {a1,b1,c1,a2,b2,c2,a3,b3,c3}{\node[vtx,minimum size=3.2pt] at (\p) {};}
\node[vtxw] at (x3) {};
\node[vtx] at (x1) {}; \node[vtx] at (x2) {};
\node[vtx] at (v) {}; \node[vtx] at (w) {};
\node[above] at (v) {$v$};
\node[below] at (w) {$w$};
\node[lbl] at ($(x1)+(0.52,-0.42)$) {$x_1$};
\node[lbl] at ($(x2)+(-0.52,-0.42)$) {$x_2$};
\node[lbl,text=black!60] at ($(x3)+(0.3,0.22)$) {$x_3$};
\node[lbl,text=blue!65!black] at (-0.3,-1.2) {$\pi_1$};
\node[lbl,text=orange!80!black,anchor=west] at ($(b2)+(0.1,0)$) {$\pi_2$};
\node[lbl,text=green!45!black,anchor=east] at ($(b3)+(-0.1,0)$) {$\pi_3$};
\end{tikzpicture}
\caption{The $2$-cycle $\Lambda$ of Lemma~\ref{lem:pole}: a $2$-sphere with poles $v,w$. The vertices $x_1,x_2$ (front) and $x_3$ (back, hollow) lie in $C(v,w)$, and each path $\pi_i$ from $v$ to $w$ runs in $C(x_i,x_{i+1})$. The band between the meridians through $x_i$ and $x_{i+1}$ is $x_i*\pi_i-x_{i+1}*\pi_i$ (shaded; the back halves of the bands of $\pi_2$ and $\pi_3$ are dashed). Its image under $\Phi$ is a pillow class. When the dotted edge $vw$ is added, each band closes up into the suspension of the loop $\pi_i+wv$ with poles $x_i$ and $x_{i+1}$.}
\label{fig:pole}
\end{figure}

\smallskip\noindent\emph{(2) Suspensions and the nerve.} For a non-edge $ab$ and a $1$-cycle $\gamma$ in the common neighbourhood of $a$ and $b$, the suspension $a*\gamma-b*\gamma$ is a $2$-cycle (Figure~\ref{fig:susp}). Using the cover of $X$ by closed vertex stars we construct a homomorphism $\Phi$ from $H_2(X;\Z)$ to the second homology of the \emph{component complex} $M$ of the cover, whose kernel is the subgroup generated by suspensions (Proposition~\ref{prop:Phi}). Once the \v Cech nerve of the cover is integrally $2$-acyclic, which holds for $\alpha<5/16$ (Lemma~\ref{lem:cech}), $H_2(M;\Z)$ is generated by \emph{pillow classes}, one for each non-edge $vw$ and each triple in the common neighbourhood of $v$ and $w$ (Lemma~\ref{lem:pillow}). Each pillow class is $\pm\Phi$ of an explicit $2$-sphere in $X$, which becomes a sum of three suspensions once the edge $vw$ is added (Lemma~\ref{lem:pole}, Figure~\ref{fig:pole}). Consequently $H_2(X;\Z)=0$ as soon as every \emph{bounded} suspension bounds, both in $X(G)$ and in $X(G+e)$ for every non-edge $e$ (Theorem~\ref{thm:main-alpha}).

\smallskip\noindent\emph{(3) A potential along the edge process.} To show that a fixed bounded suspension bounds, we grow the graph from density $p_0=(1-\eta)p$ to density $p$, one uniformly random edge at a time. Every step maps $H_2$ onto the next $H_2$, and a step that kills a nonzero class at least halves the order of $H_2$. By part~(1) this happens at most $n^{3c}p^{-6}$ times, while about $\eta n^2p$ edges are added. Exchangeability turns this into a bound of order $n^{3c}p^{-7}$ on the expected number of pairs that would still kill a class at the end (Lemma~\ref{lem:pot}). For $\alpha<2/7$ and $c$ small this is a polynomially small fraction of all pairs, and a second moment count over the placements of a fixed configuration shows that a bounded suspension bounds with probability at least $1/2$ (Proposition~\ref{prop:half}). Independent blocks of vertices then make the failure probability polynomially small, and union bounds conclude (Corollary~\ref{cor:allsus}). This is the reducing-set argument of Hoffman, Kahle and Paquette~\cite{HKP17} for Linial--Meshulam complexes, with the bound of part~(1) as the potential. The exponent $2/7$ is exactly where the potential $p^{-6}$ meets the number $n^2p$ of available pairs.

\smallskip\noindent\emph{(4) Degree one.} Theorem~\ref{thm:deg1} is proved in Section~\ref{sec:deg1} by a local-to-global inequality for $1$-cochains (Theorem~\ref{thm:cbe}), which shows that, for a set $W$ of $m/200$ vertices, every cocycle representing a nonzero class of $H^1(X[W];\F_q)$ is supported on at least a $1/401$ fraction of the edges, together with a \emph{joint killing} argument: a nonzero class extends over the remaining vertices only if their pairwise and triplewise gluing data are consistent, which has probability $\exp(-\Omega(m^2r))$ (Theorem~\ref{thm:joint}). There are at most $\exp(O(m^2r/40000))$ classes, so a union bound suffices.

\subsection{Organization}
Section~\ref{sec:prelim} collects notation, probabilistic tools, the theorems we use from the literature, and three deterministic gluing lemmas. Section~\ref{sec:deg1} proves Theorem~\ref{thm:deg1}. Section~\ref{sec:filt} proves the a priori bound and the monotonicity of $H_2$ in $p$. Section~\ref{sec:star} studies the cover by closed stars and proves the reduction to suspensions. Section~\ref{sec:cn} contains the estimates for common neighbourhoods and for the \v Cech nerve. Section~\ref{sec:pot} contains the potential argument. Section~\ref{sec:proofs} proves Theorem~\ref{thm:main} and Corollaries~\ref{cor:bouquet} and~\ref{cor:perfect}, and Section~\ref{sec:allk} proves Theorem~\ref{thm:allk}.
\section{Preliminaries}\label{sec:prelim}

\subsection{Graphs and flag complexes}
Let $G$ be a finite graph on a vertex set $V$. For $v\in V$ let $N(v)$ be its neighbourhood and $N[v]=N(v)\cup\{v\}$. For a nonempty set $A\subseteq V$ put
\[
N(A)=\bigcap_{v\in A}N(v),\quad\ N[A]=\bigcap_{v\in A}N[v],\quad\ C(a,b)=N(\{a,b\}),\quad\ \codeg(a,b)=|C(a,b)| .
\]
We call $C(a,b)$ the \emph{common neighbourhood} of $a$ and $b$. The flag complex $X=X(G)$ has the cliques of $G$ as its faces. For $S\subseteq V$ we write $X[S]=X(G[S])$ for the induced subcomplex, and $X-u=X[V\setminus\{u\}]$. In a flag complex the link and the closed star of a vertex are induced subcomplexes:
\[
\lk(v)=X[N(v)],\qquad\st(v)=X[N[v]]=v*\lk(v),
\]
and $\st(v)$ is a cone, hence acyclic. We use two elementary facts about common closed neighbourhoods.

\begin{lemma}\label{lem:centre}
Let $A\subseteq V$ be nonempty. If some $x\in A$ is adjacent to every other vertex of $A$, then $x\in N[A]$ and $X[N[A]]$ is a cone with apex $x$. Otherwise $N[A]=N(A)$, and in particular $N[A]\cap A=\emptyset$.
\end{lemma}

\begin{proof}
A vertex $x\in A$ lies in $N[A]$ if and only if it is adjacent to every other vertex of $A$, and then $N[A]\subseteq N[x]$, so every vertex of $X[N[A]]$ other than $x$ is adjacent to $x$. If no vertex of $A$ lies in $N[A]$, then $N[A]=\bigcap_{v\in A}N[v]\setminus A=N(A)$.
\end{proof}

\subsection{Chains, cones and suspensions}
All chain groups have integer coefficients unless stated otherwise. A $j$-face $\{v_0,\dots,v_j\}$ with an ordering of its vertices gives an oriented simplex $[v_0,\dots,v_j]$ in $C_j(Y)$. For a vertex $a$ of $Y$ and a chain $c=\sum\lambda_i[v^i_0,\dots,v^i_j]$ of $Y[N(a)]$ we put $a*c=\sum\lambda_i[a,v^i_0,\dots,v^i_j]$. Then
\begin{equation}\label{eq:cone}
\partial(a*c)=c-a*\partial c\quad(j\ge1),\qquad\partial(a*c)=c-\Bigl(\sum_i\lambda_i\Bigr)[a]\quad(j=0).
\end{equation}
A \emph{closed edge path} of length $L$ is a sequence $(y_0,y_1,\dots,y_L)$ of vertices with $y_L=y_0$ and $y_{i-1}y_i\in G$ for all $i$; its chain $\sum_i[y_{i-1},y_i]$ is a $1$-cycle. A \emph{chordless cycle} of length $\ell\ge3$ of a graph $H$ is a closed edge path $(y_0,\dots,y_\ell)$ with $y_0,\dots,y_{\ell-1}$ distinct such that $H$ has no edge $y_iy_j$ other than the $\ell$ edges $y_{i-1}y_i$.

\begin{lemma}\label{lem:paths}
Let $H$ be a graph. The chain of every closed edge path of length at most $L$ in $H$ is a sum of chains of chordless cycles of $H$ of length at most $L$.
\end{lemma}

\begin{proof}
Induct on the length $L$ of the path $(y_0,\dots,y_L)$. If $L\le2$ the chain is $0$. If $y_i=y_j$ for some $0\le i<j\le L-1$, the paths $(y_i,\dots,y_j)$ and $(y_0,\dots,y_i,y_{j+1},\dots,y_L)$ are closed, shorter, and their chains add up to the original chain. Otherwise the path is a simple cycle of length $L\ge3$. If it has a chord $y_iy_j$ with $2\le j-i\le L-2$, the closed paths $(y_i,y_{i+1},\dots,y_j,y_i)$ and $(y_0,\dots,y_i,y_j,y_{j+1},\dots,y_L)$ are shorter, and their chains add up to the original one because the chord occurs once in each direction. If it has no chord, it is a chordless cycle.
\end{proof}

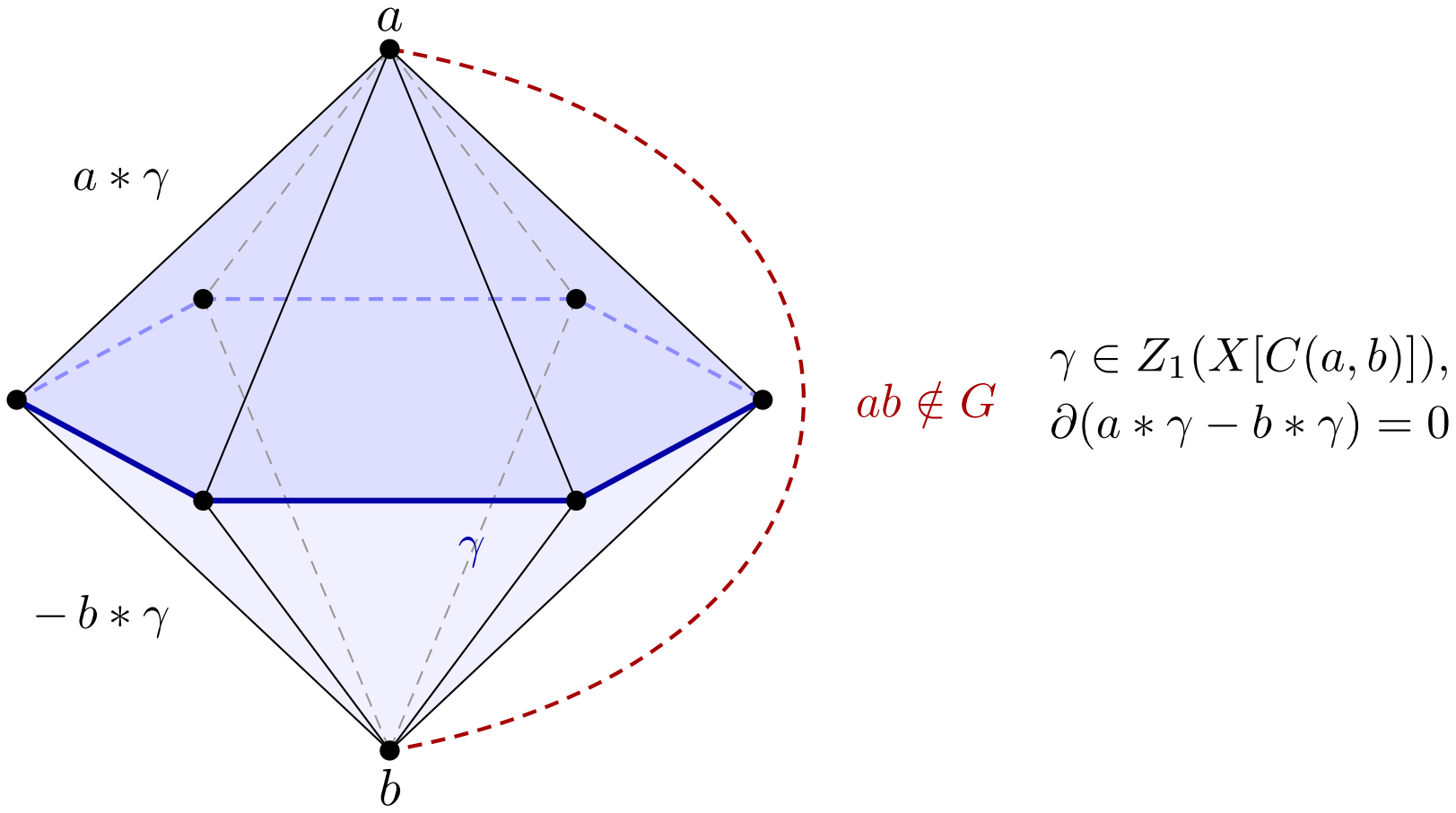
\begin{figure}[t]
\centering
\begin{tikzpicture}[scale=1.1]
\coordinate (a) at (0,2.35);
\coordinate (b) at (0,-2.35);
\foreach \i/\t in {1/0,2/60,3/120,4/180,5/240,6/300}{\coordinate (x\i) at ({2.5*cos(\t)},{0.78*sin(\t)});}
\fill[blue!13] (a) -- (x4) -- (x5) -- (x6) -- (x1) -- cycle;
\fill[blue!6] (b) -- (x4) -- (x5) -- (x6) -- (x1) -- cycle;
\begin{scope}[densely dashed,black!40]
\draw (a) -- (x2); \draw (a) -- (x3); \draw (b) -- (x2); \draw (b) -- (x3);
\draw[blue!45,thick] (x1) -- (x2) -- (x3) -- (x4);
\end{scope}
\foreach \i in {1,4,5,6}{\draw (a) -- (x\i); \draw (b) -- (x\i);}
\draw[very thick,blue!65!black] (x4) -- (x5) -- (x6) -- (x1);
\draw[densely dashed,thick,red!65!black] (a) .. controls (3.7,1.7) and (3.7,-1.7) .. (b);
\node[red!65!black,font=\small,anchor=west] at (3.0,0) {$ab\notin G$};
\foreach \i in {1,...,6}{\node[vtx] at (x\i) {};}
\node[vtx] at (a) {}; \node[above] at (a) {$a$};
\node[vtx] at (b) {}; \node[below] at (b) {$b$};
\node[font=\small,blue!65!black] at (0.55,-1.02) {$\gamma$};
\node[font=\small,anchor=east] at (-1.35,1.45) {$a*\gamma$};
\node[font=\small,anchor=east] at (-1.35,-1.45) {$-\,b*\gamma$};
\node[font=\small,align=left,anchor=west] at (4.3,0.05) {$\gamma\in Z_1(X[C(a,b)])$,\\[2pt] $\partial(a*\gamma-b*\gamma)=0$};
\end{tikzpicture}
\caption{A suspension $a*\gamma-b*\gamma$: a $1$-cycle $\gamma$ (here a $6$-cycle) in the common neighbourhood of a non-edge $ab$, coned off from both poles; back edges are dashed. It is a $2$-cycle, and by Lemma~\ref{lem:edge} the classes of this form are exactly the classes killed when the edge $ab$ is added.}
\label{fig:susp}
\end{figure}

Let $a\ne b$ be vertices of $Y=X(G)$ and let $\gamma$ be a $1$-cycle of $Y[C(a,b)]$. By~\eqref{eq:cone}, $a*\gamma-b*\gamma$ is a $2$-cycle of $Y$; when $ab\notin G$ we call it a \emph{suspension} (Figure~\ref{fig:susp}). For a $2$-chain $\tau$ of $Y[C(a,b)]$, \eqref{eq:cone} gives
\begin{equation}\label{eq:susptri}
a*\partial\tau-b*\partial\tau=\partial(b*\tau-a*\tau).
\end{equation}
If $ab\in G$, then $[a,b,x,y]$ is a face for every edge $xy$ of $Y[C(a,b)]$; writing $[a,b]*\gamma$ for the corresponding $3$-chain, a direct computation gives
\begin{equation}\label{eq:suspedge}
a*\gamma-b*\gamma=-\partial\bigl([a,b]*\gamma\bigr)\qquad(ab\in G,\ \partial\gamma=0).
\end{equation}

\subsection{Cochains}
For an abelian group $A$, a $1$-cochain $f\in C^1(Y;A)$ is a function on ordered edges with $f(y,x)=-f(x,y)$; a $0$-cochain is a function on vertices. We write $\delta h(x,y)=h(y)-h(x)$ and $\delta f(x,y,z)=f(x,y)+f(y,z)+f(z,x)$, and $Z^1,B^1,H^1$ as usual. The support size of $f$ is $|f|=\#\{xy: f(x,y)\ne0\}$. Since $H_0(Y;\Z)$ is free, the universal coefficient theorem gives isomorphisms
\begin{equation}\label{eq:uct}
H^1(Y;A)\cong\Hom\bigl(H_1(Y;\Z),A\bigr),
\end{equation}
natural with respect to maps of complexes.

\subsection{Probabilistic tools}
For $X\sim\Bin(N,q)$ with mean $\mu=Nq$ we use the Chernoff bound~\cite[Corollary~2.3]{JLR}
\begin{equation}\label{eq:chernoff}
\Pr\bigl[|X-\mu|\ge t\mu\bigr]\le2\exp(-t^2\mu/3)\qquad(0<t\le1),
\end{equation}
and the elementary bound $\Pr[X\ge s]\le\binom N{\lceil s\rceil}q^{\lceil s\rceil}\le(e\mu/s)^{s}$, valid for $s\ge e\mu$.

\begin{lemma}\label{lem:conn}
If $s\ge2$ and $se^{-qs/2}\le1/2$, then $\Pr[G(s,q)\text{ is disconnected}]\le2se^{-qs/2}$.
\end{lemma}

\begin{proof}
If $G(s,q)$ is disconnected, some set of $j\le s/2$ vertices sends no edge to its complement. Since $j(s-j)\ge js/2$, the probability is at most $\sum_{j\ge1}\binom sj(1-q)^{js/2}\le\sum_{j\ge1}(se^{-qs/2})^j\le2se^{-qs/2}$.
\end{proof}

\begin{lemma}\label{lem:janson}
Let $\cT$ be a family of $T_0$ distinct triples of $[N]$, and let $\Gamma\sim G(N,r)$ with $Nr^2\ge2$. Then
\[
\Pr\bigl[\text{no member of }\cT\text{ spans a triangle of }\Gamma\bigr]\le\exp\bigl(-T_0r/(7N)\bigr).
\]
\end{lemma}

\begin{proof}
Let $\mu=T_0r^3$ be the expected number of members of $\cT$ that span triangles, and let $\Delta$ be the sum, over ordered pairs of distinct members of $\cT$ sharing two vertices, of the probability that both span triangles. Each member shares two vertices with at most $3(N-3)$ others, and the probability is $r^5$, so $\Delta\le3T_0Nr^5$. Janson's inequality \cite[Theorems~8.1.1 and~8.1.2]{AS} gives the bound $\exp(-\mu/2)$ if $\Delta\le\mu$ and $\exp(-\mu^2/(2\Delta))$ otherwise; in both cases the probability is at most $\exp(-\mu^2/(2(\mu+\Delta)))$. Finally
\[
\frac{\mu^2}{2(\mu+\Delta)}\ge\frac{T_0^2r^6}{2T_0r^3+6T_0Nr^5}=\frac{T_0r^3}{2+6Nr^2}\ge\frac{T_0r^3}{7Nr^2}=\frac{T_0r}{7N}.\qedhere
\]
\end{proof}

\subsection{Results from the literature}
For a graph $H$ with no isolated vertices, the normalized Laplacian is $\mathcal L_H=I-\mathrm{Deg}^{-1/2}\,\mathrm{Adj}\,\mathrm{Deg}^{-1/2}$, where $\mathrm{Adj}$ is the adjacency matrix and $\mathrm{Deg}$ the diagonal matrix of degrees; its eigenvalues are $0=\lambda_1\le\lambda_2\le\dots\le2$. By the Courant--Fischer theorem,
\begin{equation}\label{eq:rayleigh}
\lambda_2(\mathcal L_H)=\min\Bigl\{\frac{\sum_{xy\in E(H)}(z_x-z_y)^2}{\sum_xd_xz_x^2}\ :\ z\ne0,\ \sum_xd_xz_x=0\Bigr\},
\end{equation}
where $d_x$ is the degree of $x$. Taking $z=\ind_Q-\mathrm{vol}(Q)/\mathrm{vol}(H)$, with $\mathrm{vol}(Q)=\sum_{x\in Q}d_x$, gives for every $Q\subseteq V(H)$
\begin{equation}\label{eq:cheeger}
e_H(Q,V(H)\setminus Q)\ge\lambda_2(\mathcal L_H)\,\frac{\mathrm{vol}(Q)\,\mathrm{vol}(V(H)\setminus Q)}{\mathrm{vol}(V(H))}.
\end{equation}

\begin{theorem}[Hoffman, Kahle and Paquette {\cite[Theorem~1.1]{HKP}}]\label{thm:HKP}
There is an absolute constant $C_0$ such that the following holds. Let $s\ge2$ and $q\ge\log s/s$, and put $d=q(s-1)$. Then, with probability at least $1-C_0se^{-d}-C_0e^{-d^{1/4}\log s}$, the eigenvalues $\lambda_2\le\lambda_3\le\cdots$ of the normalized Laplacian of the giant component of $G(s,q)$ all satisfy $|1-\lambda_i|\le C_0/\sqrt d$.
\end{theorem}

This is the case $\delta=1/2$, $\eps=1$ of~\cite[Theorem~1.1]{HKP}. In particular, when $G(s,q)$ is connected, $\lambda_2(\mathcal L_{G(s,q)})\ge1-C_0/\sqrt d$ with this probability.

\begin{theorem}[Garland~\cite{Ga}; Ballmann and \'Swi\k atkowski {\cite[Theorem~2.1]{BS}}]\label{thm:garland}
Let $\Delta$ be a finite simplicial complex in which every vertex and every edge lies in a triangle. If the link of every vertex of the $2$-skeleton of $\Delta$ is a connected graph whose normalized Laplacian has $\lambda_2>1/2$, then $H^1(\Delta;\Q)=0$.
\end{theorem}

This is the case $D=2$ of the cohomology vanishing theorem as stated in~\cite[Section~3]{K14}, applied to the $2$-skeleton, which is pure; $H^1$ depends only on the $2$-skeleton.

\begin{theorem}[Kahle {\cite[Theorem~1.1]{K14}}]\label{thm:kahleQ}
For every fixed $\delta>0$,
\[
\sup\Bigl\{\Pr\bigl[H_2(X(s,q);\Q)\ne0\bigr]\ :\ q\ge\Bigl(\frac{(2+\delta)\log s}{s}\Bigr)^{1/3}\Bigr\}\longrightarrow0\qquad(s\to\infty).
\]
\end{theorem}

Kahle states this for every function $q=q(s)$ above the threshold; choosing $q(s)$ to nearly attain the supremum for each $s$ gives the uniform form. We also use $H_2(Y;\Q)\cong H^2(Y;\Q)$ for finite complexes.

\begin{theorem}[Kahle {\cite[Theorem~3.4]{K09}}]\label{thm:kahlepi}
If $np^3-3\log n\to\infty$, then $\pi_1(X(n,p))=0$ w.h.p.
\end{theorem}

\begin{theorem}[Malen {\cite[Theorem~1.1]{Ma}}]\label{thm:malen}
Fix $\eps>0$. If $p\le n^{-1/4-\eps}$, then w.h.p.\ $X(n,p)$ collapses onto a subcomplex of dimension at most $3$.
\end{theorem}

\begin{theorem}[Babson {\cite[Theorem~1.1]{Ba}}]\label{thm:babson}
Fix $\eps>0$. If $n^{-1/2+\eps}\le p\le n^{-1/3-\eps}$, then w.h.p.\ $\pi_1(X(n,p))$ is nontrivial (and hyperbolic).
\end{theorem}

\subsection{Three gluing lemmas}

\begin{lemma}[Adding a vertex]\label{lem:vertex}
Let $Y$ be a flag complex, $u$ a vertex and $L=\lk(u)$, and suppose $L\ne\emptyset$.
\begin{enumerate}[(a)]
\item If $H_1(L;\Z)=0$, then $H_2(Y-u;\Z)\to H_2(Y;\Z)$ is surjective.
\item If $L$ is connected, then $H_1(Y-u;\Z)\to H_1(Y;\Z)$ is surjective, and the restriction $H^1(Y;A)\to H^1(Y-u;A)$ is injective for every abelian group $A$.
\end{enumerate}
\end{lemma}

\begin{proof}
$Y=(Y-u)\cup\st(u)$ with $(Y-u)\cap\st(u)=L$, and $\st(u)$ is acyclic. The reduced Mayer--Vietoris sequence contains
\[
H_2(Y-u)\to H_2(Y)\to\widetilde H_1(L)\qquad\text{and}\qquad H_1(Y-u)\to H_1(Y)\to\widetilde H_0(L),
\]
which gives the two surjectivity statements. Injectivity on $H^1$ follows from~\eqref{eq:uct}.
\end{proof}

\begin{lemma}[Adding an edge]\label{lem:edge}
Let $H$ be a graph, $ab$ a non-edge of $H$, $C=C_H(a,b)$, $Y=X(H)$ and $Y'=X(H+ab)$. Then $Y'=Y\cup(\{a,b\}*Y[C])$, where $\{a,b\}*Y[C]$ is the join of the edge $ab$ with $Y[C]$, and $Y\cap(\{a,b\}*Y[C])$ is the suspension of $Y[C]$ with poles $a,b$. If $C\neq\emptyset$, there is an exact sequence
\[
\widetilde H_1(Y[C])\xrightarrow{\ \Sigma\ }H_2(Y)\longrightarrow H_2(Y')\longrightarrow\widetilde H_0(Y[C]),
\]
where $\Sigma[\gamma]=[a*\gamma-b*\gamma]$. In particular, if $C=\emptyset$ or $H[C]$ is connected, then $H_2(Y;\Z)\to H_2(Y';\Z)$ is surjective, and its kernel consists of the classes $[a*\gamma-b*\gamma]$, $\gamma\in Z_1(Y[C])$.
\end{lemma}

\begin{proof}
The faces of $Y'$ not in $Y$ are the cliques of $H+ab$ containing both $a$ and $b$, that is, $\{a,b\}\cup\tau$ with $\tau$ a face of $Y[C]$ or $\tau=\emptyset$. This gives both identities. The join $Z=\{a,b\}*Y[C]$ is a cone, hence acyclic. If $C=\emptyset$, then $Y\cap Z$ consists of two points and the Mayer--Vietoris sequence shows that $H_2(Y)\to H_2(Y')$ is an isomorphism. If $C\ne\emptyset$, then $Y\cap Z=(a*Y[C])\cup(b*Y[C])$ is the suspension of $Y[C]$, and the Mayer--Vietoris sequence of this decomposition, whose pieces are cones meeting in $Y[C]$, gives isomorphisms $\widetilde H_1(Y\cap Z)\cong\widetilde H_0(Y[C])$ and $\widetilde H_2(Y\cap Z)\cong\widetilde H_1(Y[C])$; the latter sends $[a*\gamma-b*\gamma]$ to $\pm[\gamma]$, since the connecting map takes the boundary $\partial(a*\gamma)=\gamma$ of the part lying in $a*Y[C]$. The reduced Mayer--Vietoris sequence of $Y'=Y\cup Z$ then gives the displayed sequence (a change of sign of the first map does not affect exactness). If $H[C]$ is connected, $\widetilde H_0(Y[C])=0$.
\end{proof}

\begin{lemma}[Torsion bounds]\label{lem:hadamard}
Let $Y$ be a finite simplicial complex with $f_j$ faces of dimension $j$ and $k_0$ components. Then
\[
|\tors H_1(Y;\Z)|\le3^{(f_1-f_0+k_0)/2}\qquad\text{and}\qquad|\tors H_2(Y;\Z)|\le2^{f_2}.
\]
\end{lemma}

\begin{proof}
Let $j\in\{1,2\}$. Since $C_j/Z_j\cong B_{j-1}$ is free, $\tors H_j=\tors(C_j/B_j)=\tors\coker\partial_{j+1}$. Let $\rho=\rank\partial_{j+1}$. By the Smith normal form, $|\tors\coker\partial_{j+1}|$ is the product of the nonzero invariant factors of $\partial_{j+1}$, which equals the greatest common divisor of its $\rho\times\rho$ minors, and so is at most the absolute value of any nonzero $\rho\times\rho$ minor. By Hadamard's inequality such a minor is at most the product of the Euclidean norms of its $\rho$ columns. Each column of $\partial_{j+1}$ has $j+2$ entries $\pm1$, so the bound is $(j+2)^{\rho/2}$. For $j=1$, $\rho=\rank B_1\le\rank Z_1=f_1-f_0+k_0$; for $j=2$, $\rho\le f_2$.
\end{proof}
\section{Integral vanishing of \texorpdfstring{$H_1$}{H1}}\label{sec:deg1}

Throughout this section $c_0\in(0,1]$ is fixed, $m\to\infty$, $r=r(m)\in(0,1)$, $G=G(m,r)$, $Y=X(G)=X(m,r)$, and
\[
D=(m-2)r^2\ge m^{c_0},\qquad\eta=D^{-1/3},\qquad\lambda=\sqrt2\,C_0D^{-1/2},
\]
with $C_0$ the constant of Theorem~\ref{thm:HKP}. ($D$ is the expected codegree; for $r=1$ the complex $Y$ is a simplex.) All statements are for $m\ge m_0(c_0)$; in particular we assume $\eta,\lambda\le10^{-4}$. Note that $D\le m$, so $\eta\ge m^{-1/3}$.

\subsection{A local-to-global inequality for \texorpdfstring{$1$}{1}-cochains}

A cochain $f\in C^1(Y;A)$ is \emph{locally minimal} if for every vertex $v$ the value $0$ is a most frequent value of $w\mapsto f(v,w)$ on $N(v)$. For a vertex $v$ and $a\in A$, the cochain $f'=f+\delta(a\ind_v)$ agrees with $f$ off the edges at $v$ and has $f'(v,w)=f(v,w)-a$; moreover $\delta f'=\delta f$. Hence an element of least support in a coset $f+B^1(Y;A)$ is locally minimal.

For a graph $G$ on $m$ vertices and parameters $D,\eta,\lambda$ as above, consider the following properties.
\begin{enumerate}[label=(C\arabic*)]
\item\label{C1} Every pair of distinct vertices has codegree in $[(1-\eta)D,(1+\eta)D]$.
\item\label{C2} Every vertex has degree in $[(1-\eta)mr,(1+\eta)mr]$.
\item\label{C3} For every vertex $v$, the link graph $L_v=G[N(v)]$ is connected and $\lambda_2(\mathcal L_{L_v})\ge1-\lambda$.
\item\label{C4} Every set $H$ of at most $m/100$ vertices spans fewer than $mr|H|/10$ edges.
\end{enumerate}
Let $\cE_C$ be the event that $G=G(m,r)$ has \ref{C1}--\ref{C4}.

\begin{lemma}\label{lem:EC}
$\Pr[G(m,r)\notin\cE_C]\le\exp(-m^{c_0/5})$.
\end{lemma}

\begin{proof}
\ref{C1}: each codegree is $\Bin(m-2,r^2)$ with mean $D$, so by~\eqref{eq:chernoff} with $t=\eta$ it leaves the interval with probability at most $2e^{-\eta^2D/3}=2e^{-D^{1/3}/3}$.

\ref{C2}: each degree is $\Bin(m-1,r)$ with mean $\mu=(m-1)r\in[D,mr]$. Since $\eta m\ge m^{2/3}\ge2$, a degree outside $[(1-\eta)mr,(1+\eta)mr]$ differs from $\mu$ by at least $\eta mr-r\ge\eta\mu/2$, which by~\eqref{eq:chernoff} has probability at most $2e^{-\eta^2\mu/12}\le2e^{-D^{1/3}/12}$.

\ref{C3}: condition on $N(v)$ with $s=|N(v)|\in[(1-\eta)mr,(1+\eta)mr]$. Then $L_v\sim G(s,r)$, and $d=r(s-1)\ge(1-\eta)D-r\ge D/2$, so $rs\ge\log s$. By Lemma~\ref{lem:conn}, $L_v$ is disconnected with probability at most $2se^{-rs/2}\le2me^{-D/4}$. By Theorem~\ref{thm:HKP}, $\lambda_2(\mathcal L_{L_v})<1-C_0/\sqrt d$ with probability at most $C_0me^{-D/2}+C_0e^{-(D/2)^{1/4}}$ when $L_v$ is connected, and $C_0/\sqrt d\le\lambda$.

\ref{C4}: for $|H|=h\le m/100$, the number of edges spanned by $H$ is $\Bin(\binom h2,r)$ with mean $\mu_h\le h^2r/2\le mrh/200$. For $s=mrh/10\ge e\mu_h$ the elementary bound gives probability at most $(e\mu_h/s)^s\le(e/20)^{mrh/10}\le e^{-0.199\,mrh}$. There are at most $m^h$ sets of size $h$, and $\sum_{h\ge1}m^he^{-0.199mrh}\le2me^{-0.199mr}$ because $mr\ge D\ge m^{c_0}$.

A union bound over the at most $m^2$ vertices and pairs, with $D\ge m^{c_0}$, gives the claim for large $m$.
\end{proof}

\begin{lemma}[Local inequality; deterministic]\label{lem:local}
Let $G$ be a graph, $A$ an abelian group and $f\in C^1(X(G);A)$ locally minimal with support $S$. For a vertex $v$ let $n_v=|N(v)|$, let $d_v$ be the number of edges of $S$ at $v$, let $c_{v,1},c_{v,2},\dots$ be the sizes of the classes of the partition of $\{w\in N(v):f(v,w)\ne0\}$ by the value of $f(v,w)$, let $c_v=\max_ic_{v,i}$, and let $e_{\rm ch}(v)$ be the number of edges $ww'$ of $L_v$ with $f(v,w)\ne f(v,w')$. Then:
\begin{enumerate}[(a)]
\item $3|\delta f|\ge\sum_ve_{\rm ch}(v)-\sum_{e\in S}\codeg(e)$;
\item if $G$ has \ref{C1} and \ref{C3}, then for every vertex $v$ with $n_v>0$,
\[
e_{\rm ch}(v)\ge(1-\lambda-3\eta)\,D\Bigl(\frac{d_v}2+s_v\Bigr),\qquad s_v:=\frac{d_v(n_v-d_v)-\sum_ic_{v,i}^2}{2n_v}\ge\frac{d_v(n_v-d_v-c_v)}{2n_v}\ge0 .
\]
\end{enumerate}
\end{lemma}

\begin{proof}
(a) Let $ww'$ be an edge of $L_v$ with $f(v,w)\ne f(v,w')$ and $ww'\notin S$. Then $\delta f(v,w,w')=f(v,w)+f(w,w')+f(w',v)=f(v,w)-f(v,w')\ne0$. An edge $e$ lies in $L_v$ exactly when $v\in C(e)$, so there are at least $\sum_ve_{\rm ch}(v)-\sum_{e\in S}\codeg(e)$ such pairs $(v,ww')$, and each triangle arises from at most three of them.

(b) The values of $f(v,\cdot)$ partition $N(v)$ into the zero class, of size $n_v-d_v$, and the classes of sizes $c_{v,i}$. Local minimality gives $c_v\le n_v-d_v$. The degree of $w$ in $L_v$ is $\codeg(v,w)\in[(1-\eta)D,(1+\eta)D]$ by \ref{C1}, so by~\eqref{eq:cheeger} and \ref{C3}, every class $Q$ satisfies
\[
e_{L_v}(Q,N(v)\setminus Q)\ge(1-\lambda)\frac{(1-\eta)^2D^2|Q|(n_v-|Q|)}{(1+\eta)Dn_v}\ge(1-\lambda-3\eta)D\,\frac{|Q|(n_v-|Q|)}{n_v}.
\]
Summing over the classes, $e_{\rm ch}(v)=\frac12\sum_Qe_{L_v}(Q,N(v)\setminus Q)$ and
\[
\sum_Q\frac{|Q|(n_v-|Q|)}{2n_v}=\frac{n_v^2-(n_v-d_v)^2-\sum_ic_{v,i}^2}{2n_v}=\frac{d_v}2+s_v .
\]
Finally $\sum_ic_{v,i}^2\le c_v\sum_ic_{v,i}=c_vd_v$, and $c_v\le n_v-d_v$.
\end{proof}

\begin{theorem}[Local-to-global inequality; deterministic]\label{thm:cbe}
Let $G$ be a graph on $m$ vertices with \ref{C1}--\ref{C4}, where $D=(m-2)r^2$ and $\eta,\lambda\le10^{-4}$. Then for every abelian group $A$:
\begin{enumerate}[(a)]
\item every locally minimal $f\in C^1(X(G);A)$ with $0<|f|\le(1-\eta)m^2r/800$ satisfies $|\delta f|>D|f|/100$;
\item every $f\in Z^1(X(G);A)\setminus B^1(X(G);A)$ satisfies $|f|>|E(G)|/401$.
\end{enumerate}
\end{theorem}

\begin{proof}
(a) Let $S$ be the support of $f$ and suppose that $|\delta f|\le D|S|/100$. Put $\lambda'=\lambda+3\eta$. By Lemma~\ref{lem:local}, \ref{C1} and $\sum_vd_v=2|S|$,
\[
0.03\,D|S|\ge3|\delta f|\ge(1-\lambda')D\Bigl(|S|+\sum_vs_v\Bigr)-(1+\eta)D|S|,
\]
so $\sum_vs_v\le(0.03+\eta+\lambda')|S|/(1-\lambda')\le0.031|S|$.

Call $v$ \emph{light} if $s_v\ge d_v/4$, and \emph{heavy} otherwise, and let $H$ be the set of heavy vertices. Then $\sum_{v\text{ light}}d_v\le4\sum_vs_v\le0.124|S|$. A heavy vertex has $d_v>0$, and by Lemma~\ref{lem:local}(b), $d_v(n_v-d_v-c_v)/(2n_v)\le s_v<d_v/4$, so $n_v-d_v-c_v<n_v/2$; since $c_v\le d_v$, we get $d_v>n_v/4\ge(1-\eta)mr/4$ by \ref{C2}.

At least $|S|-\sum_{v\text{ light}}d_v\ge0.876|S|$ edges of $S$ have both endpoints in $H$. Hence $H\ne\emptyset$, $2|S|\ge\sum_{v\in H}d_v>(1-\eta)mr|H|/4$, and
\[
e(G[H])\ge0.876|S|>0.876(1-\eta)\frac{mr|H|}8>\frac{mr|H|}{10}.
\]
By \ref{C4}, $|H|>m/100$, and then $|S|>(1-\eta)mr|H|/8>(1-\eta)m^2r/800$, a contradiction.

(b) Let $f'$ have least support in $f+B^1$. It is locally minimal, $\delta f'=\delta f=0$, and $f'\ne0$ because $f\notin B^1$. By (a), $|f'|>(1-\eta)m^2r/800$. By \ref{C2}, $|E(G)|\le(1+\eta)m^2r/2$, so $|f|\ge|f'|>\frac{1-\eta}{400(1+\eta)}|E(G)|\ge|E(G)|/401$.
\end{proof}

\begin{lemma}[Rational vanishing and a torsion bound; deterministic]\label{lem:ratdeg1}
If $G$ has \ref{C1}--\ref{C3} with $\eta<1$ and $\lambda<1/2$, then $H_1(X(G);\Q)=0$ and $|H_1(X(G);\Z)|\le3^{|E(G)|/2}$.
\end{lemma}

\begin{proof}
By \ref{C1} every edge lies in a triangle, and by \ref{C2} every vertex lies in an edge. The link of $v$ in the $2$-skeleton of $X(G)$ is the graph $L_v$, which by \ref{C3} is connected with $\lambda_2\ge1-\lambda>1/2$. Theorem~\ref{thm:garland} gives $H^1(X(G);\Q)=0$, so $H_1(X(G);\Z)$ is finite and equals its torsion subgroup. Lemma~\ref{lem:hadamard}, with $k_0\le f_0$, gives the bound.
\end{proof}

\subsection{Joint killing by fresh vertices}
Fix $W\subseteq[m]$ with $|W|=m_W=\lceil m/200\rceil$, and let $U=[m]\setminus W$, $m_U=|U|=m-m_W\ge0.99\,m$. Write $G_W=G[W]$ and $Y_W=Y[W]=X(G_W)$, and put
\[
D_W=(m_W-2)r^2,\qquad\eta_W=D_W^{-1/3},\qquad\lambda_W=\sqrt2\,C_0D_W^{-1/2}.
\]
Since $D_W\ge D/201\ge m^{c_0}/201\ge m_W^{c_0/2}$ for large $m$, the results of the previous subsection apply to $G_W$ with $c_0/2$ in place of $c_0$. For $u\in U$ and $w\in W$ let
\[
S_u=N(u)\cap W,\qquad U_w=N(w)\cap U.
\]
The graph $G_W$, the sets $S_u$ ($u\in U$) and the graph $G[U]$ are determined by disjoint sets of pairs, so they are independent; $G_W\sim G(m_W,r)$, the $S_u$ are independent $r$-random subsets of $W$, and $G[U]\sim G(m_U,r)$. Let $\cF$ be the $\sigma$-algebra generated by $G_W$ and $(S_u)_{u\in U}$. Let $\cE_J\in\cF$ be the event that:
\begin{enumerate}[label=(J\arabic*)]
\setcounter{enumi}{-1}
\item\label{J0} $G_W$ has \ref{C1}--\ref{C4} with the parameters $m_W,D_W,\eta_W,\lambda_W$;
\item\label{J1} for every $u\in U$, $S_u\ne\emptyset$ and $G[S_u]$ is connected;
\item\label{J2} for all distinct $u,u'\in U$, $(1-\eta_W)m_Wr^2\le|S_u\cap S_{u'}|\le(1+\eta_W)m_Wr^2$;
\item\label{J3} for every $w\in W$, $|U_w|\ge(1-\eta_W)m_Ur$;
\item\label{J4} for all distinct $w,w'\in W$, $|U_w\cap U_{w'}|\ge(1-\eta_W)m_Ur^2$;
\item\label{J5} for all $w\in W$ and $u\in U$, $|N(w)\cap S_u|\le(1+\eta_W)m_Wr^2$.
\end{enumerate}

\begin{lemma}\label{lem:EJ}
$\Pr[\neg\cE_J]\le\exp(-m^{c_0/11})$.
\end{lemma}

\begin{proof}
\ref{J0} fails with probability at most $\exp(-m_W^{c_0/10})$ by Lemma~\ref{lem:EC}. For \ref{J1}: $|S_u|\sim\Bin(m_W,r)$ is at least $m_Wr/2$ except with probability $2e^{-m_Wr/12}$, and given $S_u$ with $|S_u|=s\ge m_Wr/2$, the graph $G[S_u]\sim G(s,r)$ is disconnected with probability at most $2se^{-rs/2}\le2me^{-D_W/4}$ by Lemma~\ref{lem:conn}. The quantities in \ref{J2}--\ref{J5} are binomial with means $m_Wr^2$, $m_Ur$, $m_Ur^2$ and $(m_W-1)r^2$, all at least $D_W$, so by~\eqref{eq:chernoff} with $t=\eta_W$ each bound fails with probability at most $2e^{-D_W^{1/3}/3}$. A union bound over at most $m^2$ events finishes the proof.
\end{proof}

\begin{lemma}[Consequences of $\cE_J$; deterministic]\label{lem:conseq}
On $\cE_J$:
\begin{enumerate}[(i)]
\item $H_1(Y_W;\Z)\to H_1(Y;\Z)$ is surjective, and the restriction $H^1(Y;A)\to H^1(Y_W;A)$ is injective for every abelian group $A$;
\item $T_W:=H_1(Y_W;\Z)$ is finite and $\log|T_W|\le0.28\,m_W^2r$;
\item every $f\in Z^1(Y_W;A)\setminus B^1(Y_W;A)$ satisfies $|f|>|E(G_W)|/401$.
\end{enumerate}
\end{lemma}

\begin{proof}
(i) Order $U$ as $u_1,\dots,u_{m_U}$ and put $V_j=W\cup\{u_1,\dots,u_j\}$. The link of $u_j$ in $Y[V_j]$ is $Y[S_{u_j}\cup(N(u_j)\cap\{u_1,\dots,u_{j-1}\})]$. Its graph contains the connected graph $G[S_{u_j}]$ by~\ref{J1}, and each $u_i$ with $i<j$ and $u_iu_j\in G$ is adjacent to every vertex of $S_{u_i}\cap S_{u_j}\subseteq S_{u_j}$, a set that is nonempty by~\ref{J2}. So the link is nonempty and connected, and Lemma~\ref{lem:vertex}(b), applied for $j=1,\dots,m_U$, gives~(i).

(ii) By~\ref{J0} and Lemma~\ref{lem:ratdeg1}, $T_W$ is finite with $|T_W|\le3^{|E(G_W)|/2}$, and $|E(G_W)|\le(1+\eta_W)m_W^2r/2$ by \ref{C2}. So $\log|T_W|\le\frac{\ln3}4(1+\eta_W)m_W^2r\le0.28\,m_W^2r$.

(iii) This is Theorem~\ref{thm:cbe}(b) for $G_W$.
\end{proof}

\begin{proposition}[Extension criterion; deterministic]\label{prop:crit}
Assume $\cE_J$. Let $A$ be an abelian group and $f\in Z^1(Y_W;A)$. Then $[f]$ lies in the image of the restriction $H^1(Y;A)\to H^1(Y_W;A)$ if and only if the following hold.
\begin{enumerate}
\item[(V)] For every $u\in U$ there is $\varphi_u:S_u\to A$ with $\delta\varphi_u=f$ on the edges of $G[S_u]$.
\item[(E)] For every edge $uu'$ of $G[U]$, the function $\varphi_u-\varphi_{u'}$ is constant on $S_u\cap S_{u'}$; call the constant $\kappa(u,u')$.
\item[(T)] $\kappa(u,u')+\kappa(u',u'')+\kappa(u'',u)=0$ for every triangle $uu'u''$ of $G[U]$.
\end{enumerate}
By~\ref{J1}, each $\varphi_u$ in (V) is unique up to an additive constant; changing $\varphi_u$ by a constant $c_u$ changes $\kappa(u,u')$ by $c_u-c_{u'}$, so (E) and (T) do not depend on the choice. The three conditions depend only on the class of $f$.
\end{proposition}

\begin{proof}
($\Leftarrow$) Define $F\in C^1(Y;A)$ by $F=f$ on $G_W$, $F(u,w)=\varphi_u(w)$ for $w\in S_u$, and $F(u,u')=\kappa(u,u')$ for $uu'\in G[U]$. Every triangle of $Y$ has $\delta F=0$: triangles in $W$ because $f$ is a cocycle; triangles $uww'$ with $w,w'\in S_u$ by (V); triangles $uu'w$ with $w\in S_u\cap S_{u'}$ by (E); triangles in $U$ by (T). So $F\in Z^1(Y;A)$ restricts to $f$.

($\Rightarrow$) Let $F\in Z^1(Y;A)$ restrict to $f+\delta g$, $g\in C^0(Y_W;A)$. Extending $g$ by $0$ on $U$ and replacing $F$ by $F-\delta g$ we may assume that $F$ restricts to $f$. The triangles $uww'$ give (V) with $\varphi_u=F(u,\cdot)|_{S_u}$, the triangles $uu'w$ give (E) with $\kappa(u,u')=F(u,u')$, and the triangles in $U$ give (T). If $f$ is replaced by $f+\delta h$, then $\varphi_u+h|_{S_u}$ satisfies (V), and the differences $\varphi_u-\varphi_{u'}$ are unchanged on $S_u\cap S_{u'}$.
\end{proof}

\begin{figure}[t]
\centering
\begin{tikzpicture}[scale=0.95]
\draw[rounded corners=10pt,fill=black!3] (-4.3,-2.55) rectangle (4.3,0.15);
\node at (-3.85,-2.15) {$W$};
\begin{scope}
\clip (-1.15,-1.25) ellipse (2.25 and 0.95);
\fill[violet!20] (1.15,-1.25) ellipse (2.25 and 0.95);
\end{scope}
\draw[blue!60!black,thick] (-1.15,-1.25) ellipse (2.25 and 0.95);
\draw[red!60!black,thick] (1.15,-1.25) ellipse (2.25 and 0.95);
\node[blue!60!black] at (-2.45,-1.3) {$S_u$};
\node[red!60!black] at (2.45,-1.3) {$S_{u'}$};
\node[font=\footnotesize,violet!50!black] at (0,-1.35) {$S_u\cap S_{u'}$};
\coordinate (u) at (-2.1,1.85); \coordinate (v) at (2.1,1.85); \coordinate (z) at (0,3.05);
\foreach \x/\y in {-3.1/-0.80,-2.5/-0.50,-1.9/-0.37,-1.3/-0.31,-0.55/-0.55}{\draw[blue!55!black,thin] (u) -- (\x,\y); \fill[blue!60!black] (\x,\y) circle (1.1pt);}
\foreach \x/\y in {3.1/-0.80,2.5/-0.50,1.9/-0.37,1.3/-0.31,0.55/-0.55}{\draw[red!55!black,thin] (v) -- (\x,\y); \fill[red!60!black] (\x,\y) circle (1.1pt);}
\draw[thick] (u) -- (v) -- (z) -- (u);
\node[vtx] at (u) {}; \node[left] at (u) {$u$};
\node[vtx] at (v) {}; \node[right] at (v) {$u'$};
\node[vtx] at (z) {}; \node[above] at (z) {$u''$};
\node[font=\footnotesize,align=left,anchor=west] at (4.75,2.55) {(T) around each triangle $uu'u''$:\\ \phantom{(T) }$\kappa(u,u')+\kappa(u',u'')+\kappa(u'',u)=0$};
\node[font=\footnotesize,align=left,anchor=west] at (4.75,0.95) {(V) on $G[S_u]$: $f=\delta\varphi_u$};
\node[font=\footnotesize,align=left,anchor=west] at (4.75,-1.25) {(E) on $S_u\cap S_{u'}$:\\ \phantom{(E) }$\varphi_u-\varphi_{u'}\equiv\kappa(u,u')$};
\end{tikzpicture}
\caption{Extending a class $[f]$ of $H^1(Y_W;A)$ over fresh vertices (Proposition~\ref{prop:crit}). Each fresh vertex $u$ sees $f$ on the random set $S_u=N(u)\cap W$; adjacent fresh vertices must agree on $S_u\cap S_{u'}$ up to a constant, and the constants must sum to zero around the triangles of $G[U]$.}
\label{fig:joint}
\end{figure}
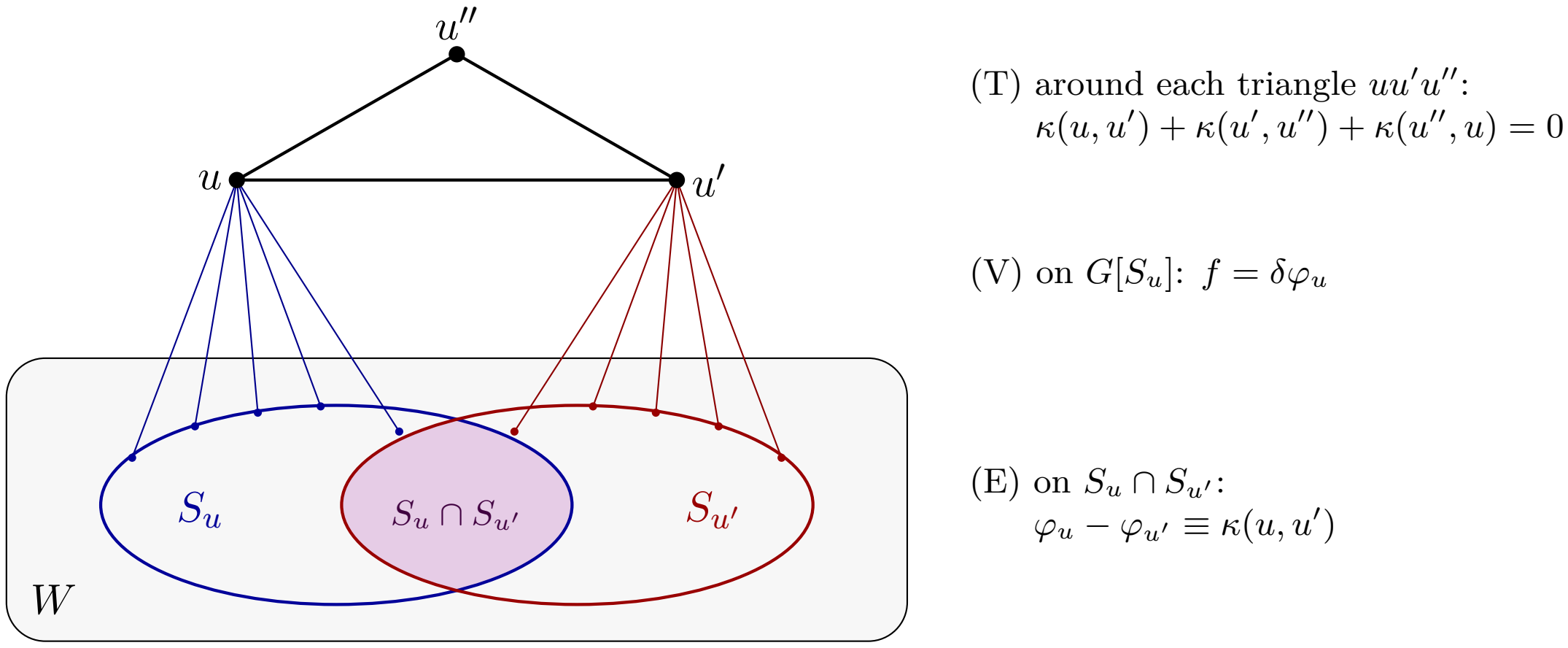

\begin{lemma}[Agreement; deterministic]\label{lem:agree}
Assume $\cE_J$. Let $0\ne[f]\in H^1(Y_W;A)$ satisfy (V), and fix the functions $\varphi_u$. For $a:U\to A$, call a pair $\{u,u'\}\subseteq U$ \emph{$a$-bad} if $\varphi_u(w)-\varphi_{u'}(w)\ne a(u)-a(u')$ for some $w\in S_u\cap S_{u'}$. Then for every $a:U\to A$ at least $\binom{m_U}2/804$ pairs are $a$-bad.
\end{lemma}

\begin{proof}
Suppose that $\eps\binom{m_U}2$ pairs are $a$-bad, and put $\psi_u=\varphi_u-a(u)$ on $S_u$. A pair $\{u,u'\}$ is $a$-bad if and only if $\psi_u\ne\psi_{u'}$ somewhere on $S_u\cap S_{u'}$.

\emph{Plurality.} For $w\in W$ the values $\psi_u(w)$, $u\in U_w$, are defined. Let $g(w)$ be a most frequent one and let $\mathrm{wr}(w)$ be the number of $u\in U_w$ with $\psi_u(w)\ne g(w)$. If $k=|U_w|$, the number of pairs in $U_w$ with different values at $w$ is at least $k(k-(k-\mathrm{wr}(w)))/2=k\,\mathrm{wr}(w)/2$, and each such pair is $a$-bad and has $w\in S_u\cap S_{u'}$. Counting pairs $(w,\{u,u'\})$ with $\{u,u'\}$ $a$-bad and $w\in S_u\cap S_{u'}$, and using \ref{J2} and \ref{J3},
\[
\sum_{w\in W}\mathrm{wr}(w)\le\Omega:=\frac{2\eps\binom{m_U}2(1+\eta_W)m_Wr^2}{(1-\eta_W)m_Ur}.
\]

\emph{Gluing.} Let $ww'$ be an edge of $G_W$ and $u\in U_w\cap U_{w'}$. Then $ww'$ is an edge of $G[S_u]$, so $f(w,w')=\psi_u(w')-\psi_u(w)$. Hence if $f(w,w')\ne\delta g(w,w')$, then $\psi_u(w)\ne g(w)$ or $\psi_u(w')\ne g(w')$. Each edge in the support of $f-\delta g$ has at least $(1-\eta_W)m_Ur^2$ such $u$ by \ref{J4}, and each pair $(w,u)$ with $\psi_u(w)\ne g(w)$ is counted for at most $|N(w)\cap S_u|\le(1+\eta_W)m_Wr^2$ edges by \ref{J5}. So
\[
|f-\delta g|\le\frac{\Omega(1+\eta_W)m_W}{(1-\eta_W)m_U}\le\frac{(1+\eta_W)^2}{(1-\eta_W)^2}\,\eps\,m_W^2r\le(1+5\eta_W)\,\eps\,m_W^2r .
\]

\emph{Conclusion.} The cocycle $f-\delta g$ represents $[f]\ne0$. By Lemma~\ref{lem:conseq}(iii) and \ref{C2} for $G_W$,
\[
\frac{(1-\eta_W)m_W^2r}{802}\le\frac{|E(G_W)|}{401}<|f-\delta g|\le(1+5\eta_W)\,\eps\,m_W^2r,
\]
so $\eps>1/804$ because $\eta_W\le10^{-4}$.
\end{proof}

\begin{lemma}[Consistent triangles]\label{lem:MW}
Let $\kappa$ be an antisymmetric function on ordered pairs of distinct elements of a set $U$ of size $N$, with values in an abelian group $A$, and let $I(\kappa)$ be the number of triples $\{x,v,w\}$ with $\kappa(x,v)+\kappa(v,w)+\kappa(w,x)\ne0$. Then there is $a:U\to A$ such that $\kappa(v,w)\ne a(v)-a(w)$ for at most $3I(\kappa)/N$ pairs $\{v,w\}$.
\end{lemma}

\begin{proof}
For $x\in U$ let $a^x(v)=\kappa(v,x)$ for $v\ne x$ and $a^x(x)=0$. For distinct $v,w\ne x$ we have $\kappa(v,w)-a^x(v)+a^x(w)=\kappa(x,v)+\kappa(v,w)+\kappa(w,x)$, and for pairs containing $x$ the difference is $0$. So $a^x$ fails exactly on the pairs $\{v,w\}$ for which $\{x,v,w\}$ is inconsistent. Each inconsistent triple is counted for three choices of $x$, so the average over $x$ of the number of failures is $3I(\kappa)/N$.
\end{proof}

\begin{theorem}[Joint killing]\label{thm:joint}
On $\cE_J$, for every abelian group $A$ and every nonzero $[f]\in H^1(Y_W;A)$,
\[
\Pr\Bigl[[f]\in\im\bigl(H^1(Y;A)\to H^1(Y_W;A)\bigr)\Bigm|\cF\Bigr]\le\exp\bigl(-m_U^2r/67600\bigr).
\]
\end{theorem}

\begin{proof}
Given $\cF$, the only randomness left is $G[U]\sim G(m_U,r)$. By Proposition~\ref{prop:crit} the event is the conjunction of (V), (E) and (T). Condition (V) is $\cF$-measurable; if it fails there is nothing to prove. Otherwise fix the $\varphi_u$ and choose $a^*:U\to A$ with the least number of $a^*$-bad pairs. By Lemma~\ref{lem:agree} there are at least $\binom{m_U}2/804$ of them. Let $P_E$ be the set of pairs $\{u,u'\}$ for which $\varphi_u-\varphi_{u'}$ is not constant on $S_u\cap S_{u'}$, and $P_\kappa$ the set of $a^*$-bad pairs not in $P_E$; every pair of $P_E$ is $a^*$-bad. Both sets are $\cF$-measurable, and one of them has at least $\binom{m_U}2/1608$ elements.

\emph{Case $|P_E|\ge\binom{m_U}2/1608$.} By (E), on the extension event no pair of $P_E$ is an edge of $G[U]$. This has probability $(1-r)^{|P_E|}\le\exp(-r\binom{m_U}2/1608)\le\exp(-m_U^2r/3300)$.

\emph{Case $|P_\kappa|\ge\binom{m_U}2/1608$.} For a pair not in $P_E$ let $\kappa(u,u')$ be the constant value of $\varphi_u-\varphi_{u'}$ on $S_u\cap S_{u'}$, which is nonempty by~\ref{J2}. Put $\tilde\kappa=\kappa$ off $P_E$ and $\tilde\kappa(u,u')=a^*(u)-a^*(u')$ on $P_E$. For every $b:U\to A$, the $b$-bad pairs are the pairs of $P_E$ together with the pairs off $P_E$ with $\kappa(u,u')\ne b(u)-b(u')$; by the choice of $a^*$, the latter are at least $|P_\kappa|$ in number, and at each of them $\tilde\kappa(u,u')\ne b(u)-b(u')$. By Lemma~\ref{lem:MW}, $I(\tilde\kappa)\ge m_U|P_\kappa|/3\ge m_U\binom{m_U}2/4824$. On the extension event, no pair of $P_E$ is an edge of $G[U]$ by (E), so every triangle of $G[U]$ has its three pairs off $P_E$, and by (T) it is $\kappa$-consistent, hence $\tilde\kappa$-consistent. So none of the $I(\tilde\kappa)$ inconsistent triples spans a triangle of $G[U]$. Since $m_Ur^2\ge0.99D\ge2$, Lemma~\ref{lem:janson} bounds the probability by
\[
\exp\Bigl(-\frac{I(\tilde\kappa)\,r}{7m_U}\Bigr)\le\exp\Bigl(-\frac{\binom{m_U}2r}{33768}\Bigr)\le\exp\Bigl(-\frac{m_U^2r}{67600}\Bigr).\qedhere
\]
\end{proof}

\begin{proof}[Proof of Theorem~\ref{thm:deg1}]
Let $c\in(0,1]$, put $c_0=c$, and let $m$ be large and $(m-2)r^2\ge m^{c}$. If $r=1$ there is nothing to prove, so let $r<1$, and fix $W$ and $U$ as above. Work on $\cE_J$. By Lemma~\ref{lem:conseq}(i), $H_1(Y;\Z)$ is a quotient of the finite group $T_W$. If $H_1(Y;\Z)\ne0$, some prime $q$ divides its order, and $H^1(Y;\F_q)\cong\Hom(H_1(Y;\Z),\F_q)\ne0$ by~\eqref{eq:uct}. The restriction to $Y_W$ of a nonzero class of $H^1(Y;\F_q)$ is a nonzero class $[f]\in H^1(Y_W;\F_q)$, by Lemma~\ref{lem:conseq}(i), and it lies in the image of the restriction map.

The group $H^1(Y_W;\F_q)\cong\Hom(T_W,\F_q)$ has $q^{d_q}$ elements, where $d_q$ is the number of cyclic summands of $q$-power order in $T_W$; thus $q^{d_q}\le|T_W|$, and $d_q>0$ for at most $\log_2|T_W|$ primes. So there are at most $|T_W|\log_2|T_W|$ pairs $(q,[f])$ with $q$ prime and $0\ne[f]\in H^1(Y_W;\F_q)$, and they are determined by $\cF$. By Theorem~\ref{thm:joint} and a union bound, on $\cE_J$,
\[
\Pr\bigl[H_1(Y;\Z)\ne0\bigm|\cF\bigr]\le|T_W|\log_2|T_W|\,e^{-m_U^2r/67600}\le\exp\Bigl(0.28\,m_W^2r+\log(m^2r)-\frac{m_U^2r}{67600}\Bigr),
\]
using Lemma~\ref{lem:conseq}(ii) and $\log_2|T_W|\le m^2r$. Since $m_W\le m/200+1$ and $m_U\ge0.99\,m$, we have $0.28\,m_W^2r\le7.1\cdot10^{-6}m^2r$ and $m_U^2r/67600\ge1.44\cdot10^{-5}m^2r$. As $m^2r\ge mD\ge m^{1+c}$, Lemma~\ref{lem:EJ} gives
\[
\Pr\bigl[H_1(Y;\Z)\ne0\bigr]\le\exp(-m^{c/11})+\exp\bigl(-7\cdot10^{-6}m^{1+c}+3\log m\bigr)\le\exp(-m^{c/12})
\]
for large $m$. This proves Theorem~\ref{thm:deg1} with $c'=c/12$.
\end{proof}
\section{The vertex filtration and monotonicity in \texorpdfstring{$p$}{p}}\label{sec:filt}

\subsection{An a priori bound}
The next theorem is the source of the potential used in Section~\ref{sec:pot}. It bounds $H_2$ of the whole complex by $H_2$ of an induced subcomplex on a set of vertices of size about $n^cp^{-3}$, independently of the number of vertices.

\begin{theorem}[A priori bound]\label{thm:tors}
Fix $c\in(0,1)$. There is $c_2=c_2(c)>0$ such that the following holds for all large $n$. Let $q\in(0,1]$, let $W_1\subseteq W$ be finite sets with $|W|\le n$ and $|W_1|=w_1\ge n^{c}q^{-3}$, and let $G\sim G(W,q)$. Then:
\begin{enumerate}[(a)]
\item with probability at least $1-\exp(-n^{c_2})$, the map $H_2(X(G[W_1]);\Z)\to H_2(X(G);\Z)$ induced by the inclusion is surjective;
\item if this map is surjective and $H_2(X(G[W_1]);\Q)=0$, then $|H_2(X(G);\Z)|\le2^{f_2(X(G[W_1]))}$;
\item $\Pr[H_2(X(G[W_1]);\Q)\ne0]\to0$ as $n\to\infty$, uniformly in $q$, $W$ and $W_1$ as above.
\end{enumerate}
\end{theorem}

\begin{proof}
(a) Order $W\setminus W_1$ as $u_1,\dots,u_k$ and put $V_j=W_1\cup\{u_1,\dots,u_{j-1}\}$. The link of $u_j$ in $X(G[V_j\cup\{u_j\}])$ is $X(G[S_j])$ with $S_j=N(u_j)\cap V_j$. The set $S_j$ is determined by the pairs between $u_j$ and $V_j$, while $G[S_j]$ is determined by pairs inside $V_j$; so, given $|S_j|=m_j$, the link is distributed as $X(m_j,q)$. Since $|V_j|\ge w_1$, \eqref{eq:chernoff} gives $m_j\ge w_1q/2\ge n^{c}q^{-2}/2$ except with probability $2e^{-w_1q/12}$. For such $m_j$ we have $(m_j-2)q^2\ge n^{c}/3\ge m_j^{c/2}$, because $m_j\le n$. Theorem~\ref{thm:deg1} with $c/2$ in place of $c$ shows that $H_1(X(G[S_j]);\Z)\ne0$ with probability at most $\exp(-m_j^{c'})\le\exp(-(n^{c}/2)^{c'})$, where $c'=c'(c/2)$. A union bound over the at most $n$ indices $j$ shows that, except with probability $\exp(-n^{c_2})$ for a suitable $c_2>0$, every link $X(G[S_j])$ is nonempty and has $H_1=0$. Then Lemma~\ref{lem:vertex}(a) shows that each map $H_2(X(G[V_j]))\to H_2(X(G[V_{j+1}]))$ is surjective, and so is their composition.

(b) If $H_2(X(G[W_1]);\Q)=0$, then $H_2(X(G[W_1]);\Z)$ is finite, hence equal to its torsion subgroup, and its order is at most $2^{f_2(X(G[W_1]))}$ by Lemma~\ref{lem:hadamard}. A surjection does not increase the order.

(c) $G[W_1]\sim G(w_1,q)$ with $w_1\ge n^c\to\infty$ and $w_1q^3\ge n^{c}\ge3\log n\ge3\log w_1$, so this is Theorem~\ref{thm:kahleQ} with $\delta=1$.
\end{proof}

\subsection{Monotonicity}
We couple the graphs $G(n,p)$, $p\in[0,1]$, by giving each pair $e$ an independent uniform label $\vartheta_e\in[0,1]$ and letting $G_p=\{e:\vartheta_e\le p\}$.

\begin{proposition}\label{prop:mono}
Fix $\eps>0$. For all large $n$ and all $n^{-1/3+\eps}\le p_0\le p\le1$, with probability at least $1-\exp(-n^{\eps})$ the inclusion induces a surjection $H_2(X(G_{p_0});\Z)\to H_2(X(G_p);\Z)$. In particular
\[
\Pr\bigl[H_2(X(n,p);\Z)\ne0\bigr]\le\Pr\bigl[H_2(X(n,p_0);\Z)\ne0\bigr]+\exp(-n^{\eps}).
\]
\end{proposition}

\begin{proof}
Let $e_1,\dots,e_k$ be the pairs of $G_p\setminus G_{p_0}$ in increasing order of label, and $H_i=G_{p_0}\cup\{e_1,\dots,e_i\}$. When $e=e_i=ab$ is added, $H_{i-1}=\{f:\vartheta_f<\vartheta_e\}$, so $C_e:=C_{H_{i-1}}(a,b)=\{x:\vartheta_{ax}<\vartheta_e,\ \vartheta_{bx}<\vartheta_e\}$ is determined by the labels of the pairs meeting $\{a,b\}$, and it contains $C_{G_{p_0}}(a,b)$. By Lemma~\ref{lem:edge}, $H_2(X(H_{i-1}))\to H_2(X(H_i))$ is surjective as soon as $H_{i-1}[C_e]$ is connected, and for that it suffices that $G_{p_0}[C_e]$ is connected.

Fix a pair $e=ab$. The labels of the pairs inside $C_e$ are independent of the labels of the pairs meeting $\{a,b\}$, so given $C_e$ with $|C_e|=s$, the graph $G_{p_0}[C_e]$ is distributed as $G(s,p_0)$. Moreover $|C_{G_{p_0}}(a,b)|\sim\Bin(n-2,p_0^2)$ is at least $np_0^2/3$ except with probability $2e^{-np_0^2/13}$. If $s\ge np_0^2/3$, Lemma~\ref{lem:conn} shows that $G(s,p_0)$ is disconnected with probability at most $2ne^{-np_0^3/6}$. A union bound over the $\binom n2$ pairs, with $np_0^3\ge n^{3\eps}$, bounds the probability that some $e_i$ has $G_{p_0}[C_{e_i}]$ disconnected by $n^2(2e^{-np_0^2/13}+2ne^{-np_0^3/6})\le\exp(-n^{\eps})$.
\end{proof}
\section{The cover by closed stars}\label{sec:star}

Throughout this section $G$ is a fixed finite graph on a totally ordered vertex set $V$, and $X=X(G)$. All homology groups have integer coefficients. For a nonempty set $A\subseteq V$ put
\[
U_A=X[N[A]]=\bigcap_{v\in A}\st(v).
\]
By Lemma~\ref{lem:centre}, $U_{\{a,b\}}$ is a cone if $ab\in G$, and $U_{\{a,b\}}=X[C(a,b)]$ if $ab\notin G$. We write $U_{ab}$ for $U_{\{a,b\}}$.

\subsection{The double complex}
For integers $s,t\ge0$ let
\[
K_{s,t}=\bigoplus_{A\subseteq V,\ |A|=s+1}C_t(U_A),
\]
with elements written $c=(c_A)_A$. For $A=\{a_0<\dots<a_s\}$ and $0\le i\le s$ put $\partial_iA=A\setminus\{a_i\}$. Define $\delta:K_{s,t}\to K_{s-1,t}$ by
\[
(\delta c)_B=\sum_{(A,i):\ \partial_iA=B}(-1)^i\,c_A,
\]
where $c_A\in C_t(U_A)\subseteq C_t(U_B)$, and let $\partial:K_{s,t}\to K_{s,t-1}$ be the simplicial boundary in each summand. Then $\delta^2=0$, $\partial^2=0$ and $\delta\partial=\partial\delta$. The augmentation $\epsilon:K_{0,t}\to C_t(X)$, $\epsilon(c)=\sum_vc_{\{v\}}$, satisfies $\epsilon\delta=0$ on $K_{1,t}$ and $\epsilon\partial=\partial\epsilon$. On the total complex $\mathrm{Tot}_j=\bigoplus_{s+t=j}K_{s,t}$ put $D=\delta+(-1)^s\partial$ on $K_{s,t}$; then $D^2=0$, and $\epsilon$, extended by zero on the columns $s\ge1$, is a chain map $\mathrm{Tot}\to C_\bullet(X)$.

\begin{lemma}\label{lem:qiso}
The chain map $\epsilon:\mathrm{Tot}\to C_\bullet(X)$ is a quasi-isomorphism.
\end{lemma}

\begin{proof}
Fix $t$. A $t$-face $\tau$ of $X$ lies in $U_A$ if and only if $A\subseteq V_\tau:=\{v:\tau\subseteq N[v]\}$, a set that contains the vertices of $\tau$. Hence the augmented row $\cdots\to K_{1,t}\to K_{0,t}\to C_t(X)\to0$ is the direct sum over the $t$-faces $\tau$ of the augmented simplicial chain complexes of the full simplices on the nonempty sets $V_\tau$, which are exact. By the acyclic assembly lemma~\cite[Lemma~2.7.3]{We}, applied to the double complex obtained from $K$ by adjoining $C_\bullet(X)$ as the column $s=-1$ (it lies in a half-plane, has finitely many nonzero terms in each total degree, and has exact rows), the total complex of the augmented double complex is acyclic. That complex is the mapping cone of $\epsilon$, so $\epsilon$ is a quasi-isomorphism.
\end{proof}

\subsection{The component complex and the homomorphism \texorpdfstring{$\Phi$}{Phi}}
For $A$ with $U_A\neq\emptyset$, let $\pi_0(U_A)$ be the set of components of $U_A$. Let $C_s(M)$ be the free abelian group on the pairs $(A,\kappa)$ with $|A|=s+1$ and $\kappa\in\pi_0(U_A)$; thus $C_s(M)=\bigoplus_{|A|=s+1}H_0(U_A)$. Define
\[
\partial_M(A,\kappa)=\sum_{i=0}^s(-1)^i(\partial_iA,\kappa_i),
\]
where $\kappa_i$ is the component of $U_{\partial_iA}$ containing $\kappa$. Then $\partial_M^2=0$; we call $(C_\bullet(M),\partial_M)$ the \emph{component complex} of the cover and write $H_s(M)$ for its homology. (It is the chain complex of the semi-simplicial set whose $s$-simplices are the pairs $(A,\kappa)$.) Let $h:K_{s,0}\to C_s(M)$ send a $0$-chain of $U_A$ to its class in $H_0(U_A)$. Then
\begin{equation}\label{eq:h}
h\circ\delta=\partial_M\circ h\ \text{ on }K_{s,0},\qquad h\circ\partial=0\ \text{ on }K_{s,1}.
\end{equation}

A $D$-cycle of degree $2$ is a triple $c=(c_0,c_1,c_2)\in K_{0,2}\oplus K_{1,1}\oplus K_{2,0}$ with
\begin{equation}\label{eq:Dcycle}
\partial c_0+\delta c_1=0\ \text{ in }K_{0,1},\qquad\delta c_2-\partial c_1=0\ \text{ in }K_{1,0}.
\end{equation}
For such $c$, \eqref{eq:h} gives $\partial_Mh(c_2)=h(\delta c_2)=h(\partial c_1)=0$.

\begin{definition}\label{def:Phi}
For $[z]\in H_2(X)$ choose, by Lemma~\ref{lem:qiso}, a $D$-cycle $c$ with $[\epsilon(c_0)]=[z]$, and put $\Phi[z]=[h(c_2)]\in H_2(M)$.
\end{definition}

If $c$ and $c'$ are two such $D$-cycles, then by Lemma~\ref{lem:qiso} $c-c'=Db$ for some $b=(b_0,b_1,b_2,b_3)\in\mathrm{Tot}_3$, and the component of $Db$ in $K_{2,0}$ is $\delta b_3+\partial b_2$; by~\eqref{eq:h}, $h(c_2)-h(c'_2)=\partial_Mh(b_3)$. So $\Phi:H_2(X)\to H_2(M)$ is a well-defined homomorphism.

Let $\mathcal S\subseteq H_2(X)$ be the subgroup generated by the classes $[a*\gamma-b*\gamma]$ of all suspensions, that is, over all non-edges $ab$ of $G$ and all $\gamma\in Z_1(X[C(a,b)])$.

\begin{proposition}\label{prop:Phi}
$\ker\Phi=\mathcal S$.
\end{proposition}

\begin{proof}
($\mathcal S\subseteq\ker\Phi$.) Let $ab\notin G$ with $a<b$, and $\gamma\in Z_1(U_{ab})$. Let $c_1\in K_{1,1}$ be $\gamma$ in the summand $\{a,b\}$, let $c_0\in K_{0,2}$ be $a*\gamma$ in the summand $\{a\}$ and $-b*\gamma$ in the summand $\{b\}$, and $c_2=0$. Then $\delta c_1$ is $\gamma$ in the summand $\{b\}$ and $-\gamma$ in the summand $\{a\}$, while $\partial c_0$ is $\gamma$ in $\{a\}$ and $-\gamma$ in $\{b\}$ by~\eqref{eq:cone}; and $\partial c_1=0=\delta c_2$. So $c$ is a $D$-cycle with $\epsilon(c_0)=a*\gamma-b*\gamma$ and $h(c_2)=0$.

($\ker\Phi\subseteq\mathcal S$.) Let $[z]\in\ker\Phi$ and let $c$ be a $D$-cycle with $[\epsilon(c_0)]=[z]$. Then $h(c_2)=\partial_Mm$ for some $m\in C_3(M)$. Choose $b_3\in K_{3,0}$ with $h(b_3)=m$, by picking a vertex in each component. Then $h(c_2-\delta b_3)=0$, so each summand of $c_2-\delta b_3$ is a $0$-chain whose coefficients add up to $0$ on every component; it is therefore a boundary, and $c_2-\delta b_3=\partial b_2$ for some $b_2\in K_{2,1}$. Replacing $c$ by $c-D(b_2+b_3)$ does not change $\epsilon(c_0)$ and makes $c_2=0$.

Now $\partial c_1=\delta c_2=0$, so each summand $(c_1)_{\{a,b\}}$ is a $1$-cycle of $U_{ab}$. If $ab\in G$, then $U_{ab}$ is a cone and $(c_1)_{\{a,b\}}=\partial\beta_{ab}$ for some $\beta_{ab}\in C_2(U_{ab})$. Let $\beta\in K_{1,2}$ have these summands on the edges and $0$ on the non-edges. Replacing $c$ by $c+D\beta=c+\delta\beta-\partial\beta$ changes $\epsilon(c_0)$ by $\epsilon(\delta\beta)=0$ and kills the summands of $c_1$ on the edges. So $c_1$ has summands $\gamma_{ab}\in Z_1(X[C(a,b)])$ on non-edges $ab$ only.

For each non-edge $ab$ let $c^{ab}$ be the $D$-cycle constructed from $\gamma_{ab}$ in the first part. Then $c'=c-\sum_{ab}c^{ab}$ is a $D$-cycle with $c'_1=0$ and $c'_2=0$, so $\partial c'_0=0$: each summand of $c'_0$ is a $2$-cycle of a cone $\st(v)$, hence a boundary, and $\epsilon(c'_0)\in B_2(X)$. Therefore $[z]=\sum_{ab}[a*\gamma_{ab}-b*\gamma_{ab}]\in\mathcal S$.
\end{proof}

\subsection{The \v Cech complex and pillow classes}
Let $\Cech=\Cech(G)$ be the simplicial complex on $V$ whose faces are the nonempty sets $A$ with $N[A]\ne\emptyset$; it is the nerve of the cover of $X$ by closed stars, and it contains $X$. The map $C_\bullet(M)\to C_\bullet(\Cech)$, $(A,\kappa)\mapsto A$, is a surjective chain map.

Let $vw$ be a non-edge and $\sigma\subseteq C(v,w)$ a set of three vertices. Then $v,w\in N[\sigma]$; let $\kappa_v$ and $\kappa_w$ be the components of $U_\sigma$ containing $v$ and $w$, and put
\[
\zeta(v,w,\sigma)=(\sigma,\kappa_v)-(\sigma,\kappa_w)\in C_2(M).
\]
If $U_{xy}$ is connected for every pair $\{x,y\}\subseteq\sigma$, then $\zeta(v,w,\sigma)$ is a cycle, and we call its class a \emph{pillow class}. It vanishes when $\kappa_v=\kappa_w$.

\begin{lemma}[Pillow classes]\label{lem:pillow}
Suppose that $U_{ab}$ is connected for every pair $\{a,b\}$ with $N[\{a,b\}]\ne\emptyset$, and that $H_2(\Cech;\Z)=0$. Then $H_2(M)$ is generated by the pillow classes $[\zeta(v,w,\sigma)]$, over all non-edges $vw$ and all $3$-sets $\sigma\subseteq C(v,w)$.
\end{lemma}

\begin{proof}
Let $K'_\bullet$ be the kernel of $C_\bullet(M)\to C_\bullet(\Cech)$. Since stars are connected and, by assumption, so is every nonempty $U_{ab}$, the map is an isomorphism in degrees $0$ and $1$, so $K'_0=K'_1=0$, and $K'_2$ is spanned by the differences $(\sigma,\kappa)-(\sigma,\kappa')$, all of which are cycles. The long exact sequence of $0\to K'\to C(M)\to C(\Cech)\to0$ contains $H_2(K')\to H_2(M)\to H_2(\Cech)=0$, so $H_2(M)$ is generated by the classes of these differences.

Let $\kappa\ne\kappa'$ be components of $U_\sigma$, and pick vertices $v\in\kappa$ and $w\in\kappa'$. If $v\in\sigma$, then $v$ is adjacent to the other two vertices of $\sigma$ and $U_\sigma$ is a cone by Lemma~\ref{lem:centre}, which is impossible; so $v\notin\sigma$, and likewise $w\notin\sigma$. Thus $v,w\in N(\sigma)$, that is, $\sigma\subseteq C(v,w)$. If $vw\in G$, the edge $vw$ would lie in $U_\sigma$ and join $\kappa$ to $\kappa'$; so $vw\notin G$. Hence $(\sigma,\kappa)-(\sigma,\kappa')=\zeta(v,w,\sigma)$.
\end{proof}

\subsection{Poles}
The next lemma is the bridge between the two halves of $H_2(X)$: every pillow class is the image under $\Phi$ of an explicit $2$-sphere which, after the non-edge $vw$ is added, becomes a sum of three suspensions.

\begin{lemma}[Poles]\label{lem:pole}
Let $vw$ be a non-edge of $G$ and $\sigma=\{x_1,x_2,x_3\}\subseteq C(v,w)$ with $x_1<x_2<x_3$. For $i\in\Z/3$ let $\pi_i$ be an edge path from $v$ to $w$ in $G[C(x_i,x_{i+1})]$, viewed as a $1$-chain with $\partial\pi_i=[w]-[v]$, and put
\[
\Lambda=\sum_{i\in\Z/3}\bigl(x_i*\pi_i-x_{i+1}*\pi_i\bigr).
\]
\begin{enumerate}[(a)]
\item $\Lambda$ is a $2$-cycle of $X$, and $\Phi[\Lambda]=-[\zeta(v,w,\sigma)]$.
\item Let $\gamma_i$ be the closed edge path obtained by following $\pi_i$ and then the edge from $w$ to $v$. Then $\gamma_i$ is a closed edge path in $(G+vw)[C(x_i,x_{i+1})]$, and
\[
\Lambda=\sum_{i\in\Z/3}\bigl(x_i*\gamma_i-x_{i+1}*\gamma_i\bigr)\quad\text{in }C_2(X(G+vw)).
\]
\end{enumerate}
\end{lemma}

\begin{proof}
(a) Define $c=(c_0,c_1,c_2)$ as follows; Figure~\ref{fig:zigzag} shows the pattern.
\begin{itemize}
\item $c_2\in K_{2,0}$ is $[v]-[w]$ in the summand $\sigma$; note $v,w\in N[\sigma]$.
\item $c_1\in K_{1,1}$ is $-\pi_1$ in the summand $\{x_1,x_2\}$, $-\pi_2$ in $\{x_2,x_3\}$, and $\pi_3$ in $\{x_1,x_3\}$; note $\pi_i\subseteq X[C(x_i,x_{i+1})]\subseteq U_{x_ix_{i+1}}$.
\item $c_0\in K_{0,2}$ is $x_1*(\pi_3-\pi_1)$, $x_2*(\pi_1-\pi_2)$ and $x_3*(\pi_2-\pi_3)$ in the summands $\{x_1\}$, $\{x_2\}$, $\{x_3\}$; these chains lie in the respective stars because $\pi_{i-1},\pi_i\subseteq X[N(x_i)]$.
\end{itemize}
Since $\partial_0\sigma=\{x_2,x_3\}$, $\partial_1\sigma=\{x_1,x_3\}$ and $\partial_2\sigma=\{x_1,x_2\}$, the chain $\delta c_2$ is $[v]-[w]$ in the summands $\{x_1,x_2\}$ and $\{x_2,x_3\}$ and $[w]-[v]$ in $\{x_1,x_3\}$; so is $\partial c_1$. Next, $\delta c_1$ is $\pi_1-\pi_3$ in $\{x_1\}$, $\pi_2-\pi_1$ in $\{x_2\}$ and $\pi_3-\pi_2$ in $\{x_3\}$, while by~\eqref{eq:cone} and $\partial\pi_i=\partial\pi_j$, $\partial c_0$ is $\pi_3-\pi_1$, $\pi_1-\pi_2$ and $\pi_2-\pi_3$ in these summands. So $c$ is a $D$-cycle. Moreover
\[
\epsilon(c_0)=x_1*(\pi_3-\pi_1)+x_2*(\pi_1-\pi_2)+x_3*(\pi_2-\pi_3)=-\Lambda .
\]
Since $\epsilon$ is a chain map, $\Lambda$ is a cycle, and $\Phi[-\Lambda]=[h(c_2)]=[(\sigma,\kappa_v)-(\sigma,\kappa_w)]$.

(b) Adding $vw$ does not change the neighbourhoods of the $x_i$, and $v,w\in C(x_i,x_{i+1})$, so $\gamma_i$ is a closed edge path in $(G+vw)[C(x_i,x_{i+1})]$. In $C_2(X(G+vw))$,
\[
x_i*\gamma_i-x_{i+1}*\gamma_i=\bigl(x_i*\pi_i-x_{i+1}*\pi_i\bigr)+[x_i,w,v]-[x_{i+1},w,v],
\]
and the last two terms cancel in the sum over $i\in\Z/3$.
\end{proof}

\begin{figure}[t]
\centering
\begin{tikzcd}[column sep=2.4em,row sep=1.9em,ampersand replacement=\&]
\Lambda\in C_2(X) \& c_0\in K_{0,2}\arrow[l,"-\epsilon"']\arrow[d,"\partial"] \& \& \\
 \& \partial c_0=-\delta c_1 \& c_1\in K_{1,1}\arrow[l,"\delta"']\arrow[d,"\partial"] \& \\
 \& \& \partial c_1=\delta c_2 \& c_2\in K_{2,0}\arrow[l,"\delta"']\arrow[d,"h"]\\
 \& \& \& \zeta(v,w,\sigma)\in C_2(M)
\end{tikzcd}
\caption{The staircase in the proof of Lemma~\ref{lem:pole}(a). Here $c_0$ has summands $x_i*(\pi_{i-1}-\pi_i)$ on the stars of the $x_i$; $c_1$ has summands $-\pi_1,-\pi_2,\pi_3$ on $U_{x_1x_2},U_{x_2x_3},U_{x_1x_3}$; and $c_2$ is the pair of points $[v]-[w]$ in the triple intersection $U_\sigma$. The class of $c_2$ in the component complex is the pillow class of $\sigma$.}
\label{fig:zigzag}
\end{figure}

\section{Common neighbourhoods and the \v Cech nerve}\label{sec:cn}

\subsection{Diameters}

\begin{lemma}\label{lem:diam}
Let $\beta\in(0,1]$ and $k=\lceil1/\beta\rceil$. For all large $N$, if $\Gamma\sim G(N,P)$ with $NP\ge N^{\beta}$, then
\[
\Pr\bigl[\diam\Gamma>k+1\bigr]\le\exp(-N^{\beta/2}),
\]
where a disconnected graph has infinite diameter.
\end{lemma}

\begin{proof}
Let $P'=1-\sqrt{1-P}\ge P/2$ and write $\Gamma=\Gamma_1\cup\Gamma_2$ with $\Gamma_1,\Gamma_2$ independent copies of $G(N,P')$. Put $\nu=NP'/8\ge N^\beta/16$.

\emph{Balls in $\Gamma_1$.} Fix a vertex $x$, let $B_j$ be the ball of radius $j$ about $x$ in $\Gamma_1$, and $F_j=B_j\setminus B_{j-1}$ (with $F_0=B_0=\{x\}$). Explore $\Gamma_1$ by breadth-first search. Given the exploration up to $B_j$, the pairs between $F_j$ and $V\setminus B_j$ are unexplored, so $|F_{j+1}|$ is binomial with $N-|B_j|$ trials and success probability $1-(1-P')^{|F_j|}\ge\min(P'|F_j|,1)/2$. We claim that, except with probability $2k\exp(-NP'/48)$, for every $j\le k$ either $|B_j|\ge N/8$ or $|F_j|\ge\nu^j$. This holds for $j=0$, and if $|B_j|\ge N/8$ then also $|B_{j+1}|\ge N/8$. If $|B_j|<N/8$ and $|F_j|\ge\nu^j$, the conditional mean of $|F_{j+1}|$ is at least $N\min(P'|F_j|,1)/4$, so by~\eqref{eq:chernoff}, $|F_{j+1}|\ge N\min(P'|F_j|,1)/8$ except with probability $2\exp(-NP'/48)$. If $P'|F_j|\ge1$ this gives $|B_{j+1}|\ge N/8$; otherwise $|F_{j+1}|\ge|F_j|NP'/8\ge\nu^{j+1}$. In either case $|B_j|\ge\min(\nu^j,N/8)$ for all $j\le k$.

\emph{Connecting balls with $\Gamma_2$.} Let $j_1=\lceil k/2\rceil$ and $j_2=\lfloor k/2\rfloor$, and let $x\ne y$. Assume the conclusion of the previous paragraph for $x$ and for $y$. If the balls $B_{j_1}(x)$ and $B_{j_2}(y)$ of $\Gamma_1$ meet, then $\mathrm{dist}_\Gamma(x,y)\le k$. Otherwise, given $\Gamma_1$, each of the $|B_{j_1}(x)||B_{j_2}(y)|$ pairs between them is an edge of $\Gamma_2$ independently with probability $P'$, and one such edge gives $\mathrm{dist}_\Gamma(x,y)\le k+1$. Now
\[
|B_{j_1}(x)|\,|B_{j_2}(y)|\,P'\ge\min\bigl(\nu^{j_1},N/8\bigr)\min\bigl(\nu^{j_2},N/8\bigr)P'\ge\min\Bigl(\frac{8\nu^{k+1}}N,\ \nu\Bigr)\ge\frac{8N^{\beta}}{16^{k+1}},
\]
using $NP'=8\nu$, $\nu\ge N^\beta/16$ and $(k+1)\beta-1\ge\beta$. So $\mathrm{dist}_\Gamma(x,y)>k+1$ with probability at most $4k\exp(-NP'/48)+\exp(-8N^\beta/16^{k+1})$. A union bound over the pairs $x,y$, with $NP'\ge N^\beta/2$, completes the proof.
\end{proof}

\begin{lemma}[Common neighbourhoods]\label{lem:cn}
Let $0<\alpha<1/3$, $p=n^{-\alpha}$, $\beta=(1-3\alpha)/(1-2\alpha)$ and $d_0=\lceil2/\beta\rceil+1$. There is $c_3=c_3(\alpha)>0$ such that, with probability at least $1-\exp(-n^{c_3})$, for every pair of distinct vertices $a,b$ of $G=G(n,p)$ the graph $G[C(a,b)]$ has at least $np^2/3$ vertices and diameter at most $d_0$.
\end{lemma}

\begin{proof}
Fix $a\ne b$. By~\eqref{eq:chernoff}, $|C(a,b)|\sim\Bin(n-2,p^2)$ lies in $[np^2/3,2np^2]$ except with probability $4e^{-np^2/13}$. The set $C(a,b)$ is determined by the pairs meeting $\{a,b\}$, so given $C(a,b)$ with $|C(a,b)|=N$, the graph $G[C(a,b)]$ is distributed as $G(N,p)$. For $N\in[np^2/3,2np^2]$ we have $Np\ge n^{1-3\alpha}/3$ and $N^{\beta/2}\le(2n^{1-2\alpha})^{\beta/2}=2^{\beta/2}n^{(1-3\alpha)/2}$, so $Np\ge N^{\beta/2}$ for large $n$. Lemma~\ref{lem:diam} with $\beta/2$ in place of $\beta$ gives diameter at most $\lceil2/\beta\rceil+1=d_0$, except with probability $\exp(-N^{\beta/4})\le\exp(-(np^2/3)^{\beta/4})$. A union bound over the $\binom n2$ pairs finishes the proof.
\end{proof}

\subsection{The \v Cech nerve is integrally \texorpdfstring{$2$}{2}-acyclic}

\begin{lemma}\label{lem:cech}
Let $1/4<\alpha<5/16$ and $p=n^{-\alpha}$. There is $c_4=c_4(\alpha)>0$ such that, with probability at least $1-\exp(-n^{c_4})$, every set of at most three vertices of $G=G(n,p)$ has a common neighbour and $H_2(\Cech(G);\Z)=0$.
\end{lemma}

\begin{proof}
\emph{A deterministic criterion.} Suppose that every $3$-set of vertices has a common neighbour, and that for every $4$-set $Q$ with $N(Q)=\emptyset$ there is a vertex $e\notin Q$ such that every $3$-subset $F\subseteq Q$ has a common neighbour $w_F$ adjacent to $e$. We show that $H_2(\Cech;\Z)=0$. By the first assumption every set of at most three vertices is a face of $\Cech$, so the $2$-skeleton of $\Cech$ is that of the full simplex on $V$. Hence $Z_2(\Cech)$ is spanned by the boundaries $\partial Q$ of the $4$-sets $Q$, and it suffices to show that each $\partial Q$ bounds in $\Cech$. If $N[Q]\ne\emptyset$, then $Q$ is a face of $\Cech$. Otherwise $N(Q)=\emptyset$; take $e$ and $w_F$ as above. Since $w_F$ is adjacent to $e$ and to every vertex of $F$, the $4$-set $\{e\}\cup F$ is a face of $\Cech$. The cone $e*\partial Q=\sum_F\pm(\{e\}\cup F)$ is therefore a $3$-chain of $\Cech$, and $\partial(e*\partial Q)=\partial Q$ by~\eqref{eq:cone}.

\emph{Probability.} A fixed $3$-set has no common neighbour with probability $(1-p^3)^{n-3}\le\exp(-np^3/2)$. Now fix a $4$-set $Q$ and reveal the pairs between $Q$ and $V\setminus Q$. For each $3$-subset $F\subseteq Q$ let $C_F$ be the set of vertices outside $Q$ adjacent to every vertex of $F$. A vertex lying in two of these sets is adjacent to all of $Q$; so on the event $N(Q)=\emptyset$ the four sets $C_F$ are pairwise disjoint. By~\eqref{eq:chernoff}, all four satisfy $np^3/3\le|C_F|\le2np^3$, except with probability $16e^{-np^3/13}$. Let $V'=V\setminus(Q\cup\bigcup_FC_F)$, so that $|V'|\ge n/2$. The pairs inside $V\setminus Q$ are still unrevealed. For $e\in V'$ let $\cA_e$ be the event that $e$ has a neighbour in each $C_F$. These events depend on disjoint sets of pairs, so they are independent, and since the $C_F$ are disjoint and $p|C_F|\ge np^4/3$ with $np^4=n^{1-4\alpha}\le1$,
\[
\Pr[\cA_e]=\prod_F\bigl(1-(1-p)^{|C_F|}\bigr)\ge\Bigl(\frac{np^4}6\Bigr)^4,
\]
using $1-e^{-x}\ge\min(x,1)/2$. Hence no $e\in V'$ satisfies $\cA_e$ with probability at most
\[
\Bigl(1-\frac{n^4p^{16}}{6^4}\Bigr)^{n/2}\le\exp\Bigl(-\frac{n^{5-16\alpha}}{2592}\Bigr).
\]
If $\cA_e$ holds, $e\notin Q$ and each $F$ has a common neighbour $w_F\in C_F$ adjacent to $e$. Since $5-16\alpha>0$ and $1-3\alpha>0$, a union bound over the at most $n^4$ sets $Q$ and $n^3$ triples completes the proof.
\end{proof}
\section{The potential argument}\label{sec:pot}

\subsection{Parameters}\label{sec:params}
Throughout this section and the next, $\alpha\in(1/4,2/7)$ is fixed, $p=n^{-\alpha}$, and
\[
\beta=\frac{1-3\alpha}{1-2\alpha},\quad d_0=\Bigl\lceil\frac2\beta\Bigr\rceil+1,\quad L_0=2d_0+1,\quad\eta=\frac1{12L_0},\quad p_0=(1-\eta)p,\quad c=\theta=\frac{2-7\alpha}8 .
\]
Then $0<c<1-3\alpha$ and $7\alpha+3c+\theta<2$. All statements are for $n\ge n_0(\alpha)$.

\subsection{The edge process}
Let $W$ be a set with $n/\log^2n\le|W|\le n$, and $\nu=\binom{|W|}2$. Let $e_1,\dots,e_\nu$ be a uniformly random ordering of the pairs of $W$, and $G_t=\{e_1,\dots,e_t\}$. Independently of the ordering, let $t_0\sim\Bin(\nu,p_0)$ and, given $t_0$, let $t_1-t_0\sim\Bin(\nu-t_0,p'')$, where $(1-p_0)(1-p'')=1-p$. Then:
\begin{enumerate}[label=(P\arabic*)]
\item\label{P1} each pair lies in $G_{t_0}$ with probability $p_0$, in $G_{t_1}\setminus G_{t_0}$ with probability $p-p_0$, and outside $G_{t_1}$ with probability $1-p$, independently over pairs; in particular $G_{t_0}\sim G(W,p_0)$ and $G_{t_1}\sim G(W,p)$;
\item\label{P2} with $\cF_t=\sigma(t_0,t_1,e_1,\dots,e_t)$, conditionally on $\cF_t$ the pair $e_{t+1}$ is uniform among the $\nu-t$ non-edges of $G_t$;
\item\label{P3} the law of $(t_0,t_1,(G_t)_t)$ is invariant under permutations of $W$.
\end{enumerate}
For~\ref{P1}: a uniformly random set of $t_0\sim\Bin(\nu,p_0)$ pairs is a $p_0$-random set of pairs, and given it, the next $t_1-t_0$ pairs form a $p''$-random set of the remaining pairs; finally $(1-p_0)p''=p-p_0$.

\emph{Frozen test sets.} For a pair $e=ab$ of $W$ let $C^0_e=C_{G_{t_0}}(a,b)$ and $L^0_e=X(G_{t_0}[C^0_e])$; these do not change after time $t_0$. For $t\ge t_0$ let
\[
R_t=\bigl\{e=ab\notin G_t:\ a*\gamma-b*\gamma\notin B_2(X(G_t);\Z)\text{ for some }\gamma\in Z_1(L^0_e)\bigr\}.
\]
For $e=ab$ and $\gamma\in Z_1(L^0_e)$, the chain $a*\gamma-b*\gamma$ is a $2$-cycle of $X(G_t)$, because $a$ and $b$ are adjacent in $G_{t_0}\subseteq G_t$ to every vertex of $\gamma$. We call the elements of $R_t$ \emph{reducing pairs}.

\begin{lemma}[Reducing pairs; deterministic]\label{lem:red}
Let $t_0\le t\le t'$.
\begin{enumerate}[(a)]
\item $R_{t'}\subseteq R_t$.
\item Let $e\in R_t$. If the graph $G_t[C_{G_t}(e)]$ is connected and $H_2(X(G_t);\Z)$ is finite, then
\[
|H_2(X(G_t+e);\Z)|\le\tfrac12|H_2(X(G_t);\Z)|.
\]
\end{enumerate}
\end{lemma}

\begin{proof}
(a) A non-edge of $G_{t'}$ is a non-edge of $G_t$, and $B_2(X(G_t))\subseteq B_2(X(G_{t'}))$.

(b) Let $e=ab$ and $\gamma$ witness $e\in R_t$. The class $[a*\gamma-b*\gamma]\in H_2(X(G_t))$ is nonzero, and it lies in the kernel of $H_2(X(G_t))\to H_2(X(G_t+e))$ by~\eqref{eq:suspedge}, since $\gamma\subseteq X(G_t)[C_{G_t}(a,b)]$. By Lemma~\ref{lem:edge} this map is surjective, so $|H_2(X(G_t+e))|=|H_2(X(G_t))|/|\ker|\le|H_2(X(G_t))|/2$.
\end{proof}

\begin{lemma}[The potential]\label{lem:pot}
There is an event $\cA$ with $\Pr[\cA]\to1$, uniformly in $W$, such that
\[
\Ex\bigl[|R_{t_1}|;\cA\bigr]\le\eta^{-1}n^{3c}p^{-7}.
\]
\end{lemma}

\begin{proof}
Fix $W_1\subseteq W$ with $|W_1|=w_1=\lceil n^{c}p_0^{-3}\rceil$; this is possible since $n/\log^2n\ge w_1$ for large $n$. Let $\cA=\cA_0\cap\cA_1\cap\cT$, where:
\begin{itemize}
\item $\cA_0$: $H_2(X(G_{t_0}[W_1]);\Q)=0$, and $H_2(X(G_{t_0}[W_1]);\Z)\to H_2(X(G_{t_0});\Z)$ is surjective;
\item $\cA_1$: for every pair $\{a,b\}\subseteq W$ the graph $G_{t_0}[C_{G_{t_0}}(a,b)]$ is connected, and every $3$-subset of $W$ has a common neighbour in $G_{t_0}$;
\item $\cT$: $t_0\le(1+\eta)p_0\nu$ and $t_1-t_0\ge\eta p\nu/2$.
\end{itemize}
By~\ref{P1} and Theorem~\ref{thm:tors} at density $p_0$, $\Pr[\cA_0]\to1$. Since $|W|p_0^3\ge n^{1-3\alpha}/(2\log^2n)$, a $3$-set has no common neighbour in $G_{t_0}$ with probability at most $\exp(-(|W|-3)p_0^3)$, and, as in the proof of Proposition~\ref{prop:mono}, the graph $G_{t_0}[C_{G_{t_0}}(a,b)]$ is disconnected with probability at most $4e^{-|W|p_0^2/13}+2|W|e^{-|W|p_0^3/6}$; so $\Pr[\cA_1]\to1$. Finally $\Pr[\cT]\to1$ by~\eqref{eq:chernoff}, since $p''\ge\eta p$. For every $t$, the event $\cA\cap\{t_0\le t\}$ lies in $\cF_t$.

\emph{Every later step is a quotient.} On $\cA_1$ let $t\ge t_0$, let $ab$ be a non-edge of $G_t$, and put $C_t=C_{G_t}(a,b)$, $C_{t_0}=C_{G_{t_0}}(a,b)\subseteq C_t$. The graph $G_t[C_t]$ contains the connected graph $G_{t_0}[C_{t_0}]$, which is nonempty because every $3$-set containing $a$ and $b$ has a common neighbour, and every $u\in C_t\setminus C_{t_0}$ is adjacent in $G_{t_0}$ to a common $G_{t_0}$-neighbour of $a,b,u$, which lies in $C_{t_0}$. So $G_t[C_t]$ is connected, and by Lemma~\ref{lem:edge} the map $H_2(X(G_t))\to H_2(X(G_{t+1}))$ is surjective for every $t\ge t_0$.

\emph{The count.} On $\cA_0\cap\cA_1$, the group $H_2(X(G_{t_0}))$ is finite of order at most $2^{f_2(X(G_{t_0}[W_1]))}$ by Theorem~\ref{thm:tors}(b), the orders $|H_2(X(G_t))|$, $t\ge t_0$, are non-increasing, and by Lemma~\ref{lem:red}(b) each step $t\in[t_0,t_1)$ with $e_{t+1}\in R_t$ at least halves the order. Hence
\[
S:=\#\{t:t_0\le t<t_1,\ e_{t+1}\in R_t\}\le f_2\bigl(X(G_{t_0}[W_1])\bigr)\qquad\text{on }\cA_0\cap\cA_1 .
\]

\emph{Exchangeability.} For each $t$, the variable $\ind\{t_0\le t<t_1\}\ind_\cA|R_t|$ is $\cF_t$-measurable, and $R_t$ consists of non-edges of $G_t$, so by~\ref{P2}, $\Pr[e_{t+1}\in R_t\mid\cF_t]=|R_t|/(\nu-t)$ on $\{t_0\le t\}$. Using Lemma~\ref{lem:red}(a) and $\cA\subseteq\cT$,
\[
\Ex[S;\cA]=\Ex\Bigl[\sum_{t=t_0}^{t_1-1}\frac{|R_t|}{\nu-t};\cA\Bigr]\ge\Ex\Bigl[\frac{t_1-t_0}\nu\,|R_{t_1}|;\cA\Bigr]\ge\frac{\eta p}2\,\Ex\bigl[|R_{t_1}|;\cA\bigr].
\]
On the other hand, given $t_0$, the graph $G_{t_0}$ is a uniformly random set of $t_0$ pairs, so
\[
\Ex\bigl[f_2(X(G_{t_0}[W_1]))\bigm|t_0\bigr]=\binom{w_1}3\frac{(t_0)_3}{(\nu)_3}\le\binom{w_1}3\Bigl(\frac{t_0}\nu\Bigr)^3,
\]
which on $\cT$ is at most $(1+\eta)^3p_0^3w_1^3/6=(1+o(1))(1+\eta)^3n^{3c}p_0^{-6}/6$. Therefore $\Ex[S;\cA]\le(1+o(1))(1+\eta)^3n^{3c}p_0^{-6}/6$, and
\[
\Ex\bigl[|R_{t_1}|;\cA\bigr]\le(1+o(1))\frac{(1+\eta)^3}{(1-\eta)^6}\cdot\frac{n^{3c}p^{-7}}{3\eta}\le\eta^{-1}n^{3c}p^{-7},
\]
because $L_0\ge7$, so $\eta\le1/84$ and $(1+\eta)^3(1-\eta)^{-6}<3/2$.
\end{proof}

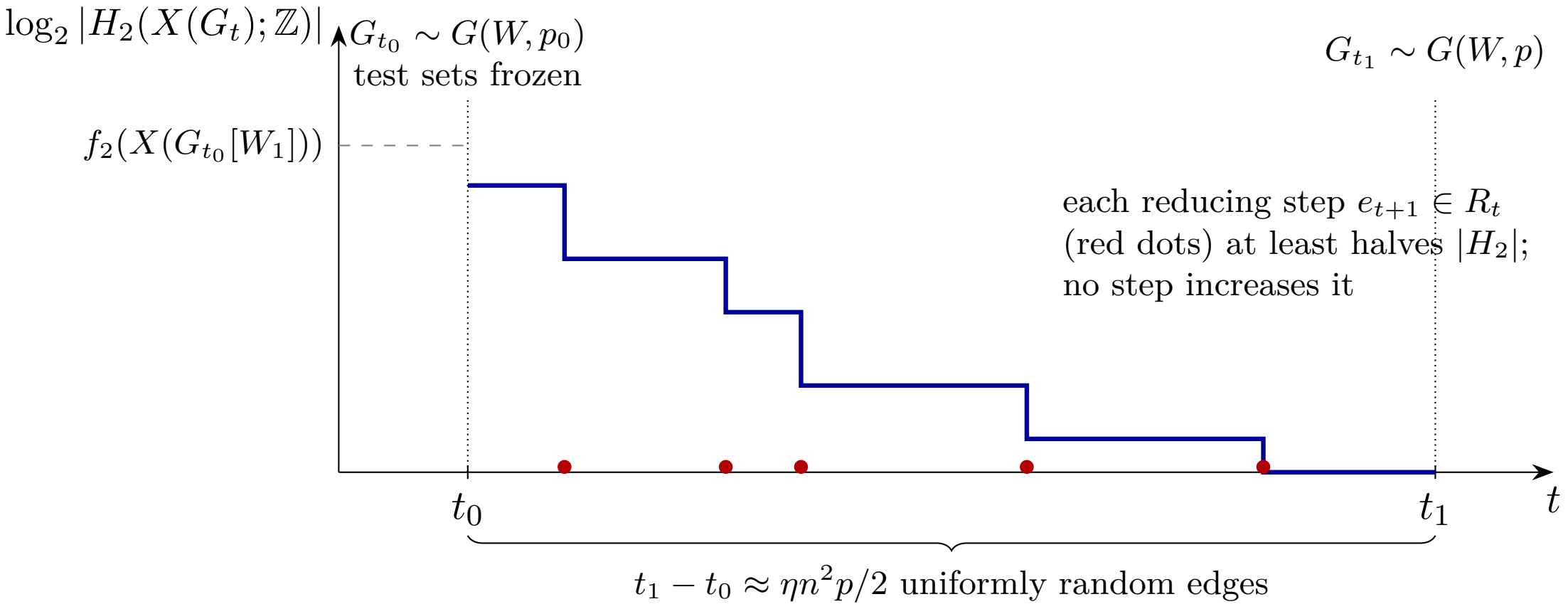
\begin{figure}[t]
\centering
\begin{tikzpicture}[x=1cm,y=0.62cm]
\draw[-{Stealth[length=2mm]}] (0,0) -- (11.3,0) node[below] {$t$};
\draw[-{Stealth[length=2mm]}] (0,0) -- (0,6.7) node[left,align=right,font=\small] {$\log_2|H_2(X(G_t);\Z)|$};
\draw (1.2,0.1) -- (1.2,-0.1) node[below] {$t_0$};
\draw (10.2,0.1) -- (10.2,-0.1) node[below] {$t_1$};
\draw[densely dotted] (1.2,0) -- (1.2,5.6);
\draw[densely dotted] (10.2,0) -- (10.2,5.6);
\node[font=\footnotesize,align=center] at (1.2,6.3) {$G_{t_0}\sim G(W,p_0)$\\ test sets frozen};
\node[font=\footnotesize,align=center] at (10.2,6.3) {$G_{t_1}\sim G(W,p)$};
\draw[dashed,black!50] (0,4.9) -- (1.2,4.9);
\node[left,font=\footnotesize] at (0,4.9) {$f_2(X(G_{t_0}[W_1]))$};
\draw[very thick,blue!60!black] (1.2,4.3) -- (2.1,4.3) -- (2.1,3.2) -- (3.6,3.2) -- (3.6,2.4) -- (4.3,2.4) -- (4.3,1.3) -- (6.4,1.3) -- (6.4,0.5) -- (8.6,0.5) -- (8.6,0.0) -- (10.2,0.0);
\foreach \x in {2.1,3.6,4.3,6.4,8.6}{\node[circle,fill=red!70!black,inner sep=1.3pt] at (\x,0.08) {};}
\draw[decorate,decoration={brace,amplitude=4pt,mirror}] (1.2,-0.95) -- (10.2,-0.95) node[midway,below=4pt,font=\footnotesize] {$t_1-t_0\approx\eta n^2p/2$ uniformly random edges};
\node[font=\footnotesize,align=left,anchor=west] at (6.6,3.4) {each reducing step $e_{t+1}\in R_t$\\ (red dots) at least halves $|H_2|$;\\ no step increases it};
\end{tikzpicture}
\caption{The potential argument (Lemma~\ref{lem:pot}). Along the edge process the order of $H_2$ never increases, and it at least halves at every reducing step, so there are at most $f_2(X(G_{t_0}[W_1]))\approx n^{3c}p^{-6}/6$ reducing steps among the $\approx\eta n^2p/2$ steps between $t_0$ and $t_1$. Because the reducing sets are nested and each step picks a uniformly random non-edge, the expected number of reducing pairs left at time $t_1$ is $O(n^{3c}p^{-7})$, which is $o(n^{2-\theta})$ exactly when $\alpha<2/7$.}
\label{fig:potential}
\end{figure}

\subsection{One bounded suspension}
For $4\le\ell\le L_0$ let $H_\ell$ be the graph on $V_0=\{a,b,x_1,\dots,x_\ell\}$ with the edges $x_ix_{i+1}$ ($i\in\Z/\ell$), $ax_i$ and $bx_i$ ($1\le i\le\ell$). Let $\gamma_\ell$ be the closed edge path $(x_1,x_2,\dots,x_\ell,x_1)$ and $z_\ell=a*\gamma_\ell-b*\gamma_\ell$, a suspension in $X(H_\ell)$. An induced copy of $H_\ell$ in a graph $G$ is the same thing as a non-edge $ab$ of $G$ together with a chordless cycle of length $\ell$ in $G[C(a,b)]$, and $z_\ell$ is then the corresponding suspension (Figure~\ref{fig:susp} shows the case $\ell=6$).

\begin{proposition}\label{prop:half}
Let $4\le\ell\le L_0$, let $V_0\subseteq W$ with $n/\log^2n\le|W|\le n$, and let $G$ be the random graph on $W$ with $G[V_0]=H_\ell$ and with independent $p$-coins on all other pairs. Then $\Pr\bigl[z_\ell\in B_2(X(G);\Z)\bigr]\ge1/2$.
\end{proposition}

\begin{proof}
Run the edge process on $W$. For an injective map $\phi:V_0\to W$, let $I_\phi$ be the indicator that $\phi(H_\ell)\subseteq G_{t_0}$ and $G_{t_1}[\phi(V_0)]=\phi(H_\ell)$, and let $J_\phi=I_\phi\ind\{\phi(z_\ell)\notin B_2(X(G_{t_1}))\}$. Put $\Xi=\sum_\phi I_\phi$ and $\Xi'=\sum_\phi J_\phi$, and let $\iota$ be the inclusion $V_0\subseteq W$. By~\ref{P3},
\begin{equation}\label{eq:ratio}
\Pr\bigl[z_\ell\notin B_2(X(G_{t_1}))\bigm|I_\iota=1\bigr]=\frac{\Ex\Xi'}{\Ex\Xi}.
\end{equation}

\emph{Counting.} If $J_\phi=1$, then $\phi(\gamma_\ell)\in Z_1(L^0_{\phi(a)\phi(b)})$ and $\phi(a)\phi(b)\notin G_{t_1}$, so $\phi(a)\phi(b)\in R_{t_1}$. For a pair $\{u,u'\}$, the number of $\phi$ with $I_\phi=1$ and $\{\phi(a),\phi(b)\}=\{u,u'\}$ is at most $2Q_{uu'}$, where $Q_{uu'}$ is the number of labelled $\ell$-cycles, that is, sequences $(y_1,\dots,y_\ell)$ of distinct vertices with $y_iy_{i+1}$ an edge for $i\in\Z/\ell$, in $G_{t_0}[C_{G_{t_0}}(u,u')]$. Let $\cA'$ be the event that $Q_{uu'}\le|W|^{\theta}(2|W|p_0^3)^\ell$ for all pairs. On $\cA\cap\cA'$, with $\cA$ from Lemma~\ref{lem:pot},
\[
\Xi'\le2|W|^\theta(2|W|p_0^3)^\ell\,|R_{t_1}| .
\]

\emph{The event $\cA'$.} Fix $u\ne u'$, let $C=C_{G_{t_0}}(u,u')$ and $s=|C|$. Then $s\le2|W|p_0^2$ except with probability $2e^{-|W|p_0^2/4}$, and given $C$, the graph $G_{t_0}[C]$ is distributed as $G(s,p_0)$. Let $k=\lceil3/\theta\rceil$. Expanding $Q^k$, where $Q$ is the number of labelled $\ell$-cycles of $G(s,p_0)$, over $k$-tuples of labelled $\ell$-cycles, a tuple whose union has $j$ vertices has at least $j$ edges, since every vertex of the union has degree at least $2$; and there are at most $s^j(k\ell)^{k\ell}$ tuples whose union has $j$ vertices. Hence
\[
\Ex Q^k\le\sum_{j\le k\ell}(k\ell)^{k\ell}s^jp_0^j\le(k\ell)^{k\ell+1}\max(1,sp_0)^{k\ell}.
\]
For $s\le2|W|p_0^2$ we have $\max(1,sp_0)\le2|W|p_0^3$, and Markov's inequality gives $\Pr[Q_{uu'}>|W|^\theta(2|W|p_0^3)^\ell]\le2e^{-|W|p_0^2/4}+(k\ell)^{k\ell+1}|W|^{-3}$. A union bound over the pairs gives $\Pr[\cA']\to1$, uniformly in $W$.

\emph{Expectations.} We have $\Ex\Xi=(|W|)_{\ell+2}\,p_0^{3\ell}(1-p)^{\binom{\ell+2}2-3\ell}\ge\frac12|W|^{\ell+2}p_0^{3\ell}$. We claim that $\Ex\Xi^2\le(1+o(1))(\Ex\Xi)^2$. Write $\Ex\Xi^2=\sum_{\phi,\psi}\Pr[I_\phi=I_\psi=1]$. If $|\phi(V_0)\cap\psi(V_0)|\le1$, the two indicators depend on disjoint sets of pairs, and these terms contribute at most $(\Ex\Xi)^2$. If $T=\phi(V_0)\cap\psi(V_0)$ has $j\ge2$ elements, the term vanishes unless $\phi(H_\ell)[T]=\psi(H_\ell)[T]=:F$, and then
\[
\Pr[I_\phi=I_\psi=1]=\Pr[I_\phi=1]\Pr[I_\psi=1]\,p_0^{-e(F)}(1-p)^{-\binom j2+e(F)}.
\]
For fixed $\phi$ there are at most $(\ell+2)^{2(\ell+2)}|W|^{\ell+2-j}$ maps $\psi$ with $|\phi(V_0)\cap\psi(V_0)|=j$. The graph $F$ is isomorphic to a subgraph of $H_\ell$ on $j$ vertices, so $e(F)\le3j-6$ if it contains both poles, $e(F)\le2j-2$ if it contains one, and $e(F)\le j$ otherwise. In each case $|W|^{-j}p_0^{-e(F)}\le n^{-j+\alpha e(F)+o(1)}\to0$, because $1-3\alpha>0$. So the terms with $j\ge2$ contribute $o((\Ex\Xi)^2)$.

By the Cauchy--Schwarz inequality, for every event $\cB$,
\[
\Ex[\Xi';\cB]\le\Ex[\Xi;\cB]\le\bigl(\Ex\Xi^2\,\Pr[\cB]\bigr)^{1/2}\le(1+o(1))\,\Ex\Xi\,\Pr[\cB]^{1/2}.
\]
Taking $\cB=(\cA\cap\cA')^c$, and using the counting bound, Lemma~\ref{lem:pot} and $|W|\ge n/\log^2n$,
\[
\frac{\Ex\Xi'}{\Ex\Xi}\le\frac{2|W|^\theta(2|W|p_0^3)^\ell\,\eta^{-1}n^{3c}p^{-7}}{\frac12|W|^{\ell+2}p_0^{3\ell}}+2\Pr[\cB]^{1/2}\le\frac{2^{L_0+2}\log^4n}{\eta}\,n^{7\alpha+3c+\theta-2}+2\Pr[\cB]^{1/2}\longrightarrow0.
\]

\emph{Unfreezing.} By~\ref{P1}, conditionally on $G_{t_1}[V_0]=H_\ell$, each of the $3\ell$ edges of $H_\ell$ lies in $G_{t_0}$ independently with probability $p_0/p=1-\eta$. So $\Pr[H_\ell\not\subseteq G_{t_0}\mid G_{t_1}[V_0]=H_\ell]\le3\ell\eta\le1/4$. Since $\{I_\iota=1\}=\{G_{t_1}[V_0]=H_\ell\}\cap\{H_\ell\subseteq G_{t_0}\}$, \eqref{eq:ratio} gives
\[
\Pr\bigl[z_\ell\notin B_2(X(G_{t_1}))\bigm|G_{t_1}[V_0]=H_\ell\bigr]\le\frac14+\frac{\Ex\Xi'}{\Ex\Xi}\le\frac14+o(1).
\]
By~\ref{P1}, $G_{t_1}$ conditioned on $G_{t_1}[V_0]=H_\ell$ has the law of $G$, which proves the proposition for large $n$.
\end{proof}

\subsection{All bounded suspensions}
For a graph $G'$ on $[n]$ let $(\mathrm S)_{G'}$ be the statement: \emph{for every non-edge $ab$ of $G'$ and every closed edge path $\gamma$ of length at most $L_0$ in $G'[C(a,b)]$, the suspension $a*\gamma-b*\gamma$ lies in $B_2(X(G');\Z)$.}

\begin{corollary}\label{cor:allsus}
For every $K>0$ and all $n\ge n_0(\alpha,K)$, with $G=G(n,p)$,
\[
\Pr\bigl[(\mathrm S)_G\text{ fails, or }(\mathrm S)_{G+e}\text{ fails for some non-edge }e\text{ of }G\bigr]\le n^{-K}.
\]
\end{corollary}

\begin{proof}
\emph{Reduction to the configurations $H_\ell$.} Let $ab$ be a non-edge and $\gamma$ a closed edge path of length at most $L_0$ in $G[C(a,b)]$. By Lemma~\ref{lem:paths}, $\gamma$ is a sum of chordless cycles of $G[C(a,b)]$ of length at most $L_0$, and $\gamma'\mapsto a*\gamma'-b*\gamma'$ is linear. A chordless cycle of length $3$ is the boundary of a triangle $\tau$ of $X[C(a,b)]$, and then $a*\partial\tau-b*\partial\tau$ bounds by~\eqref{eq:susptri}. A chordless cycle $(y_1,\dots,y_\ell,y_1)$ with $4\le\ell\le L_0$ spans an induced cycle of $G$, all of whose vertices are adjacent to $a$ and to $b$; so $\phi(a)=a$, $\phi(b)=b$, $\phi(x_i)=y_i$ defines an injective map $\phi:V_0\to[n]$ with $G[\phi(V_0)]=\phi(H_\ell)$, and the suspension is $\phi(z_\ell)$. Hence $(\mathrm S)_G$ fails only if, for some $\ell\in[4,L_0]$ and some injective $\phi:V_0\to[n]$, we have $G[\phi(V_0)]=\phi(H_\ell)$ and $\phi(z_\ell)\notin B_2(X(G))$.

\emph{Blocks.} Fix $\ell$ and $\phi$, and condition on $G[\phi(V_0)]=\phi(H_\ell)$. Split $[n]\setminus\phi(V_0)$ into $k=\lceil K'\log n\rceil$ disjoint blocks $B_1,\dots,B_k$ of size $\lfloor(n-\ell-2)/k\rfloor$, so that $W_j=\phi(V_0)\cup B_j$ has $n/\log^2n\le|W_j|\le n$. The events $\{\phi(z_\ell)\in B_2(X[W_j])\}$ depend on disjoint sets of pairs, so they are conditionally independent, and by Proposition~\ref{prop:half} each has conditional probability at least $1/2$. A boundary in $X[W_j]$ is a boundary in $X$. So $\phi(z_\ell)\notin B_2(X)$ with conditional probability at most $2^{-k}\le n^{-K'\ln2}$. A union bound over $\ell\le L_0$ and the at most $n^{L_0+2}$ maps $\phi$, with $K'$ large, gives $\Pr[(\mathrm S)_G\text{ fails}]\le n^{-K-3}$.

\emph{One added edge.} Fix a pair $e$. Conditionally on $e\notin G$, the graph $G+e$ has the law of $G(n,p)$ conditioned on containing $e$. Hence $\Pr[e\notin G,\ (\mathrm S)_{G+e}\text{ fails}]\le\Pr[(\mathrm S)_{G}\text{ fails}]/p\le n^{-K-3+\alpha}$. A union bound over the $\binom n2$ pairs completes the proof.
\end{proof}
\section{Proofs of Theorem~\ref{thm:main} and its corollaries}\label{sec:proofs}

\begin{theorem}\label{thm:main-alpha}
Let $\alpha\in(1/4,2/7)$ and $K>0$ be fixed, and $p=n^{-\alpha}$. Then for all large $n$,
\[
\Pr\bigl[H_2(X(n,p);\Z)\ne0\bigr]\le n^{-K}.
\]
\end{theorem}

\begin{proof}
Let $G=G(n,p)$, $X=X(G)$, and let $d_0$ and $L_0=2d_0+1$ be as in Section~\ref{sec:params}. Consider the events:
\begin{enumerate}[label=(E\arabic*)]
\item\label{E1} for every pair of distinct vertices $a,b$, the graph $G[C(a,b)]$ is nonempty, connected, and has diameter at most $d_0$;
\item\label{E2} every set of at most three vertices has a common neighbour, and $H_2(\Cech(G);\Z)=0$;
\item\label{E3} $(\mathrm S)_G$ holds, and $(\mathrm S)_{G+e}$ holds for every non-edge $e$ of $G$.
\end{enumerate}
By Lemmas~\ref{lem:cn} and~\ref{lem:cech} and Corollary~\ref{cor:allsus}, they fail with probability at most $n^{-K}$ for large $n$. We show that they imply $H_2(X;\Z)=0$.

\emph{The suspensions vanish.} Let $ab$ be a non-edge. By~\ref{E1} the graph $G[C(a,b)]$ is connected of diameter at most $d_0$. A breadth-first spanning tree of it has depth at most $d_0$, so its fundamental cycles are closed edge paths of length at most $2d_0+1=L_0$, and they form a basis of the cycle space $Z_1(G[C(a,b)])=Z_1(X[C(a,b)])$. By $(\mathrm S)_G$ and linearity, $a*\gamma-b*\gamma\in B_2(X)$ for every $\gamma\in Z_1(X[C(a,b)])$. Hence $\mathcal S=0$, and by Proposition~\ref{prop:Phi} the homomorphism $\Phi:H_2(X)\to H_2(M)$ is injective.

\emph{The pillow classes vanish.} By~\ref{E1}, every $U_{ab}$ is connected: it is a cone if $ab\in G$ and equals $X[C(a,b)]$ otherwise. By~\ref{E2} and Lemma~\ref{lem:pillow}, $H_2(M)$ is generated by the pillow classes $[\zeta(v,w,\sigma)]$. Fix a non-edge $vw$ and $\sigma=\{x_1,x_2,x_3\}\subseteq C(v,w)$ with $x_1<x_2<x_3$. By~\ref{E1} there are edge paths $\pi_i$ from $v$ to $w$ in $G[C(x_i,x_{i+1})]$ of length at most $d_0$. Let $\Lambda$ and $\gamma_i$ be as in Lemma~\ref{lem:pole}; each $\gamma_i$ is a closed edge path of length at most $d_0+1\le L_0$ in $(G+vw)[C(x_i,x_{i+1})]$. If $x_ix_{i+1}\in G$, then $x_i*\gamma_i-x_{i+1}*\gamma_i$ bounds in $X(G+vw)$ by~\eqref{eq:suspedge}. If $x_ix_{i+1}\notin G$, then $x_ix_{i+1}$ is a non-edge of $G+vw$, and $x_i*\gamma_i-x_{i+1}*\gamma_i$ bounds in $X(G+vw)$ by $(\mathrm S)_{G+vw}$. By Lemma~\ref{lem:pole}(b), $\Lambda\in B_2(X(G+vw))$. So $[\Lambda]$ lies in the kernel of $H_2(X(G))\to H_2(X(G+vw))$, which by Lemma~\ref{lem:edge} consists of suspension classes, that is, lies in $\mathcal S=0$. By Lemma~\ref{lem:pole}(a), $[\zeta(v,w,\sigma)]=-\Phi[\Lambda]=0$. Hence $H_2(M)=0$.

\emph{Conclusion.} $\Phi$ is injective and its target vanishes, so $H_2(X;\Z)=0$.
\end{proof}

\begin{proof}[Proof of Theorem~\ref{thm:main}]
Let $\eps>0$ and $K>0$, and put $\alpha_0=\max(2/7-\eps,15/56)\in(1/4,2/7)$ and $p_0=n^{-\alpha_0}$. For $p\ge n^{-2/7+\eps}$ we have $p\ge p_0$: if $\eps\le1/56$ then $\alpha_0=2/7-\eps$, and otherwise $p\ge n^{-2/7+1/56}=p_0$. Also $p_0\ge n^{-2/7}=n^{-1/3+1/21}$. By Proposition~\ref{prop:mono} with $1/21$ in place of $\eps$, and Theorem~\ref{thm:main-alpha} with $K+1$ in place of $K$,
\[
\Pr\bigl[H_2(X(n,p);\Z)\ne0\bigr]\le\Pr\bigl[H_2(X(n,p_0);\Z)\ne0\bigr]+e^{-n^{1/21}}\le n^{-K-1}+e^{-n^{1/21}}\le n^{-K}
\]
for all large $n$, uniformly in $p\in[n^{-2/7+\eps},1]$.
\end{proof}

\begin{proof}[Proof of Corollary~\ref{cor:bouquet}]
Let $n^{-2/7+\eps}\le p\le n^{-1/4-\eps}$. Then $np^3\ge n^{1/7+3\eps}$, so by Theorems~\ref{thm:malen}, \ref{thm:kahlepi} and~\ref{thm:main}, w.h.p.\ $X=X(n,p)$ collapses onto a subcomplex $Y$ of dimension at most $3$, $\pi_1(X)=0$ and $H_2(X;\Z)=0$. Collapses are homotopy equivalences, so $\pi_1(Y)=0$, $H_1(Y;\Z)=H_2(Y;\Z)=0$, $H_i(Y;\Z)=0$ for $i\ge4$, and $H_3(Y;\Z)=Z_3(Y)$ is free of some rank $\beta$, because $Y$ has no faces of dimension $4$. By the Hurewicz theorem~\cite[Theorem~4.32]{Hat}, $Y$ is $2$-connected and the Hurewicz map $\pi_3(Y)\to H_3(Y;\Z)$ is an isomorphism. Choose maps $f_i:S^3\to Y$, $1\le i\le\beta$, whose classes map to a basis of $H_3(Y;\Z)$. The map $\bigvee_if_i:\bigvee_{i=1}^\beta S^3\to Y$ induces an isomorphism on all homology groups, and both spaces are simply connected CW complexes, so it is a homotopy equivalence~\cite[Corollary~4.33]{Hat}. Hence $X\simeq\bigvee_{i=1}^\beta S^3$ with $\beta=\rank H_3(X;\Z)$.

To count the spheres, note that $\chi(X)=1-\beta$, so with $f_j$ the number of $j$-faces of $X$,
\[
|\beta-f_3|\le1+f_0+f_1+f_2+\sum_{j\ge4}f_j .
\]
Let $\mu_j=\Ex f_j=\binom n{j+1}p^{\binom{j+1}2}$. Then $\mu_3=\binom n4p^6\to\infty$, $\mu_2/\mu_3=4/((n-3)p^3)\to0$, and $\mu_0/\mu_3,\mu_1/\mu_3\to0$ as well. For $j\ge4$, $\mu_{j+1}/\mu_j\le np^{j+1}\le np^5\le1/2$, so $\sum_{j\ge4}\mu_j\le2\mu_4$, and $\mu_4/\mu_3=(n-4)p^4/5\le n^{-4\eps}$. By Markov's inequality, $(1+f_0+f_1+f_2+\sum_{j\ge4}f_j)/\mu_3\to0$ in probability. Finally $f_3$ counts the copies of $K_4$ in $G(n,p)$, and
\[
\frac{\mathrm{Var}f_3}{\mu_3^2}\le C\sum_{j=2}^4n^{-j}p^{-\binom j2}=C\bigl(n^{-2}p^{-1}+n^{-3}p^{-3}+n^{-4}p^{-6}\bigr)\to0,
\]
where the sum runs over the number $j$ of common vertices of two copies; so $f_3/\mu_3\to1$ in probability by Chebyshev's inequality. Hence $\beta/\mu_3\to1$ in probability.
\end{proof}

\begin{proof}[Proof of Corollary~\ref{cor:perfect}]
Let $n^{-1/2+\eps}\le p\le n^{-1/3-\eps}$. Then $(n-2)p^2\ge n^{2\eps}/2\ge n^{\eps}$, so Theorem~\ref{thm:deg1} with $m=n$, $r=p$ and $c=\eps$ gives $H_1(X(n,p);\Z)=0$ w.h.p. Since $H_1(X;\Z)$ is the abelianization of $\pi_1(X)$, the fundamental group is perfect, and by Theorem~\ref{thm:babson} it is nontrivial w.h.p.
\end{proof}
\section{All degrees}\label{sec:allk}

In this section we prove Theorem~\ref{thm:allk}. Kahle's proof of $k$-connectivity~\cite{K09} applies a nerve theorem to the cover by closed stars, and its binding constraint is that every $2k+1$ vertices have a common neighbour. Run on homology instead, the nerve argument reduces degree $k$ to lower degrees on common neighbourhoods, which are again random flag complexes; the binding constraint becomes the common neighbourhoods of pairs.

\begin{lemma}[Polynomial failure probabilities]\label{lem:rates}
Let $\eps>0$ and $K>0$ be fixed. For all large $m$ and all $q\in(0,1]$:
\begin{enumerate}[(a)]
\item if $q\ge m^{-1+\eps}$, then $G(m,q)$ is disconnected with probability at most $m^{-K}$;
\item if $q\ge m^{-1/2+\eps}$, then $\widetilde H_i(X(m,q);\Z)\ne0$ for some $i\le1$ with probability at most $m^{-K}$;
\item if $q\ge m^{-2/7+\eps}$, then $\widetilde H_i(X(m,q);\Z)\ne0$ for some $i\le2$ with probability at most $m^{-K}$.
\end{enumerate}
\end{lemma}

\begin{proof}
We may assume $\eps<1/2$. (a) By Lemma~\ref{lem:conn} the probability is at most $2me^{-qm/2}\le2me^{-m^{\eps}/2}$. (b) Connectivity is (a), and $(m-2)q^2\ge m^{\eps}$, so Theorem~\ref{thm:deg1} applies with $c=\eps$. (c) Use (b) and Theorem~\ref{thm:main}.
\end{proof}

\begin{lemma}[Homological nerve lemma; deterministic]\label{lem:hnerve}
Let $X$ be a flag complex on a vertex set $V$ and $k\ge1$, and let $U_A=X[N[A]]$ as in Section~\ref{sec:star}. Suppose that
\begin{enumerate}[label=(N\arabic*)]
\item\label{N1} every set of at most $k+2$ vertices has a common closed neighbour, and
\item\label{N2} for every $A\subseteq V$ with $2\le|A|\le k+1$, the complex $U_A$ is connected and $H_t(U_A;\Z)=0$ for $1\le t\le k+1-|A|$.
\end{enumerate}
Then $\widetilde H_i(X;\Z)=0$ for $0\le i\le k$.
\end{lemma}

\begin{proof}
Filtering the total complex of the double complex $K$ of Section~\ref{sec:star} by columns gives a first-quadrant spectral sequence with $E^1_{s,t}=\bigoplus_{|A|=s+1}H_t(U_A)$ and $d^1$ induced by $\delta$, which converges to $H_{s+t}(\mathrm{Tot})\cong H_{s+t}(X)$ by Lemma~\ref{lem:qiso}; see~\cite[Section~5.6]{We}. By~\ref{N1}, $U_A\ne\emptyset$ whenever $|A|\le k+2$.

\emph{Rows $t\ge1$.} Stars are cones, so $E^1_{0,t}=0$. If $s\ge1$, $t\ge1$ and $s+t\le k$, then $2\le s+1\le k$ and $t\le k-s=k+1-(s+1)$, so $E^1_{s,t}=0$ by~\ref{N2}.

\emph{Row $t=0$.} For $s\le k$, every $U_A$ with $|A|=s+1$ is nonempty and connected, so in degrees $s\le k$ the complex $(E^1_{\bullet,0},d^1)$ is the simplicial chain complex of the full simplex $\Delta$ on $V$. In degree $k+1$, every $(k+2)$-set $A$ contributes at least one generator $(A,\kappa)$, and $d^1(A,\kappa)=\partial A$. Hence the image of $d^1$ in degree $k$ contains $B_k(\Delta)=Z_k(\Delta)$. So $E^2_{s,0}=H_s(\Delta)=0$ for $1\le s\le k-1$, $E^2_{k,0}=0$, and $E^2_{0,0}=\Z$.

Thus $E^2_{s,t}=0$ whenever $1\le s+t\le k$, and hence $E^\infty_{s,t}=0$ there, so $H_i(X)=0$ for $1\le i\le k$. No differential enters or leaves $E^r_{0,0}$, so $H_0(X)\cong E^\infty_{0,0}=\Z$ and $X$ is connected.
\end{proof}

\begin{proof}[Proof of Theorem~\ref{thm:allk}]
Put $\alpha_0=1$, $\alpha_1=1/2$ and $\alpha_j=2/(4j-1)$ for $j\ge2$; this sequence is decreasing. For $j\ge0$ let $\mathrm P(j)$ be the statement: \emph{for every $\eps>0$ and $K>0$, for all large $m$ and all $q\in[m^{-\alpha_j+\eps},1]$, the probability that $\widetilde H_i(X(m,q);\Z)\ne0$ for some $i\le j$ is at most $m^{-K}$.} Lemma~\ref{lem:rates} gives $\mathrm P(0)$, $\mathrm P(1)$ and $\mathrm P(2)$. For $k=2$, Theorem~\ref{thm:allk} is $\mathrm P(2)$ together with Theorem~\ref{thm:kahlepi} and the Hurewicz theorem, as at the end of this proof.

Let $k\ge3$, assume $\mathrm P(0),\dots,\mathrm P(k-1)$, and let $\eps,K>0$. Write $p=n^{-\alpha}$ with $0\le\alpha\le\alpha_k-\eps$, and for $2\le s\le k+1$ put $t_s=k+1-s$.

\emph{Exponents.} We claim that there is $\theta=\theta(k,\eps)>0$ such that
\begin{equation}\label{eq:exponents}
(k+2)\alpha\le1-\theta\qquad\text{and}\qquad\frac{\alpha}{1-s\alpha}\le\alpha_{t_s}-\theta\quad(2\le s\le k+1).
\end{equation}
First, $(k+2)\alpha_k=(2k+4)/(4k-1)<1$ for $k\ge3$. The second inequality, without the margin $\theta$, reads as follows:
\begin{itemize}
\item for $s=2$, $t_s=k-1\ge2$, and $\alpha/(1-2\alpha)<2/(4k-5)$ is equivalent to $\alpha<2/(4k-1)=\alpha_k$;
\item for $3\le s\le k-1$, $t_s\ge2$, and $\alpha/(1-s\alpha)<2/(4t_s-1)$ is equivalent to $\alpha<2/(4k+3-2s)$, a bound larger than $\alpha_k$;
\item for $s\in\{k,k+1\}$, $t_s\in\{1,0\}$, and both inequalities are equivalent to $\alpha<1/(k+2)$, which is larger than $\alpha_k$ for $k\ge3$.
\end{itemize}
All left-hand sides increase with $\alpha$, and $\alpha\le\alpha_k-\eps$, so~\eqref{eq:exponents} holds with a margin $\theta$ depending only on $k$ and $\eps$.

\emph{Condition~\ref{N1}.} A fixed set of at most $k+2$ vertices has no common neighbour with probability at most $(1-p^{k+2})^{n-k-2}\le\exp(-n^{\theta}/2)$, by~\eqref{eq:exponents}. A union bound over the at most $n^{k+2}$ sets shows that~\ref{N1} fails with probability at most $n^{k+2}e^{-n^{\theta}/2}$.

\emph{Condition~\ref{N2}.} Let $A$ be a set of $s$ vertices, $2\le s\le k+1$. If some vertex of $A$ is adjacent to all other vertices of $A$, then $U_A$ is a cone by Lemma~\ref{lem:centre}. Otherwise $U_A=X[N(A)]$. The set $N(A)$ is determined by the pairs meeting $A$, so given $|N(A)|=m$, the complex $X[N(A)]$ is distributed as $X(m,p)$. Since $|N(A)|\sim\Bin(n-s,p^s)$, \eqref{eq:chernoff} gives $m\ge n^{1-s\alpha}/3$ except with probability $2\exp(-n^{1-s\alpha}/13)$; note $1-s\alpha\ge\theta$. For $n^{1-s\alpha}/3\le m\le n$, \eqref{eq:exponents} gives $p\ge m^{-\alpha_{t_s}+\theta/2}$ for large $n$: indeed $p=n^{-\alpha}$ and $\alpha\le(\alpha_{t_s}-\theta)(1-s\alpha)\le(\alpha_{t_s}-\theta/2)(1-s\alpha)-\theta^2/2$, while $m^{-\alpha_{t_s}+\theta/2}\le(n^{1-s\alpha}/3)^{-\alpha_{t_s}+\theta/2}$. So, by $\mathrm P(t_s)$ with $\theta/2$ in place of $\eps$ and a large $K'$ in place of $K$, the complex $U_A$ fails to be connected with $H_t(U_A;\Z)=0$ for $1\le t\le t_s$ with probability at most $m^{-K'}\le(n^{\theta}/3)^{-K'}$. A union bound over the at most $n^{k+1}$ sets $A$, with $K'\theta>K+k+2$, shows that~\ref{N2} fails with probability at most $n^{-K}/2$.

By Lemma~\ref{lem:hnerve}, $\widetilde H_i(X;\Z)=0$ for all $i\le k$ outside an event of probability at most $n^{-K}$, uniformly in $\alpha\in[0,\alpha_k-\eps]$. This proves $\mathrm P(k)$, and the displayed bound of Theorem~\ref{thm:allk}. Finally, $np^3\ge n^{1-3\alpha_k}\to\infty$ polynomially, so $\pi_1(X)=0$ w.h.p.\ by Theorem~\ref{thm:kahlepi}, and a simply connected complex with $\widetilde H_i(X;\Z)=0$ for $i\le k$ is $k$-connected by the Hurewicz theorem.
\end{proof}

\begin{remark}\label{rem:exponents}
Only the pairs bind in~\eqref{eq:exponents}. The common neighbourhood of a non-edge is $X(m,p)$ with $m\approx np^2$, which sits at exponent $\alpha/(1-2\alpha)$ relative to its size; hence $1/\alpha_k=1/\alpha_{k-1}+2$. Started from degree one alone ($\alpha_1=1/2$) the recursion would give $\alpha_2=1/4$ and $\alpha_k=1/(2k)$; Theorem~\ref{thm:main} raises the starting value to $\alpha_2=2/7$, and the recursion turns this into $\alpha_k=2/(4k-1)$ for all $k\ge2$. Kahle's exponent is $1/(2k+1)=2/(4k+2)$.
\end{remark}

\section*{Statement on AI use}
Claude assisted with coding.

\end{document}